\documentclass[skinny,nocolour]{jt-calcs}
\usepackage{mathrsfs}
\usepackage{tikz-cd}

\usepackage[
backend=biber,
style=alphabetic,
sorting=anyt,
maxalphanames=4,
url=false,
doi=false,
isbn=false
]{biblatex}
\setlist[enumerate,1]{label={\normalfont (\roman*).}}

\newcommand{\DMod}[1]{{\mathcal{D}^b(#1)}}

\newcommand{\cF}{{\mathcal{F}}}
\newcommand{\cH}{{\mathcal{H}}}
\newcommand{\cA}{{\mathcal{A}}}
\newcommand{\cB}{{\mathcal{B}}}
\newcommand{\cG}{\mathcal{G}}
\newcommand{\cO}{\mathcal{O}}
\newcommand{\cS}{{\mathcal{S}}}
\newcommand{\cT}{{\mathcal{T}}}
\newcommand{\cV}{{\mathcal{V}}}

\newcommand{\cf}[2][]{{\operatorname{cf}_{#1}(#2)}}
\newcommand{\twist}[2]{{{}^{#1}{#2}}}
\newcommand{\abs}[1]{{\lvert {#1} \rvert}}
\newcommand{\iprod}[2]{{\langle #1, #2 \rangle}}
\newcommand{\dprod}[2]{{( #1 , #2 )}}
\newcommand{\LL}{\mathbb{L}}
\newcommand{\EE}{\mathbb{E}}
\newcommand{\ab}{\mathrm{ab}}
\newcommand{\ur}{\mathrm{ur}}
\renewcommand{\ss}{\mathrm{ss}}

\DeclareMathOperator{\Ab}{Ab}
\DeclareMathOperator{\Aso}{Aso}
\newcommand{\Pin}{A}

\newcommand{\triv}{\mathbb{1}}

\newcommand{\NN}{\mathbb{N}}
\newcommand{\kk}{\Bbbk}
\newcommand{\RR}{\mathbb{R}}

\newcommand{\Lang}{\mathscr{L}}

\renewcommand{\Irr}[2][]{{\operatorname{Irr}_{#1}(#2)}}
\newcommand{\Br}[1]{{\operatorname{Br}(#1)}}

\newcommand{\tensor}[3][\KK]{{{#2} \otimes_{#1} {#3}}}

\let\leq\leqslant
\let\wt\widetilde

\title{Turull's Conjecture for Finite Reductive Groups at the Defining Prime}
\author{Anton Farmar and Jay Taylor}
\mscno{2020}{20C33}{20C15, 16K50}
\keywords{McKay conjecture, Turull's conjecture, Schur indices, Brauer groups, finite reductive groups, Gelfand--Graev characters}
\address{(A. Farmar) Department of Mathematics, The University of Manchester, Oxford Road, Manchester, M13 9PL, UK}
\email{anton.farmar@manchester.ac.uk}
\address{(J. Taylor) Department of Mathematics, The University of Manchester, Oxford Road, Manchester, M13 9PL, UK}
\email{jay.taylor@manchester.ac.uk}

\begin{document}
\vspace{0.5\baselineskip}
\begin{center}
\emph{Dedicated to the memory of Paul Fong and Bhama Srinivasan.}
\end{center}

\begin{abstract}
Turull has conjectured that there is a McKay bijection which preserves character fields and Schur indices over the $p$-adic field. He proved his conjecture holds for the general linear group, special linear group, and any group in between, when $p$ is the defining prime. We generalise his result to any finite reductive group at the defining prime.
\end{abstract}

\section{Introduction}\label{sec:intro}
\begin{pa}
We fix a prime $p$ and denote by $\Irr[p']{G}$ the set of irreducible characters of $G$ whose degree is coprime to $p$. The McKay Conjecture, which is now a theorem \cite{cabanes-spath:2026:mckay}, states that if $G$ is a finite group and $U \leq G$ is a Sylow $p$-subgroup with normaliser $B = \rN_G(U)$ then there is a bijection $\Irr[p']{G} \to \Irr[p']{B}$.

In this paper we are concerned with two, as yet unresolved, refinements of the McKay Conjecture proposed by Navarro \cite{navarro:2004:mckay-galois} and Turull \cite{turull:2008:strengthening}. Roughly, Navarro conjectured the existence of a McKay bijection $\Irr[p']{G} \to \Irr[p']{B}$ that preserves character fields over $\QQ_p$, and Turull conjectured that one may additionally arrange that the $\QQ_p$-Schur indices agree.
\end{pa}

\begin{pa}
Navarro's conjecture has been reduced to quasisimple groups \cite{navarro-spath-vallejo:2020:galois-mckay-reduction} and, via this reduction, the case $p=2$ has been settled by Ruhstorfer--Schaeffer Fry \cite{ruhstorfer-schaeffer-fry:2025:mckay-navarro-prime-2}. At the time of writing there is no reduction of Turull's conjecture to quasisimple groups. However, by analogy with Navarro's conjecture, one expects any bijection in a reduction to satisfy equivariance under automorphisms and compatibility with central characters.

We note that some cases of Turull's conjecture follow cheaply from Navarro's conjecture. For instance, when $p = 2$ a $p'$-degree character has odd degree, so its Schur index, which divides its degree, is odd. As the $\QQ_2$-Schur index of an irreducible character is either $1$ or $2$ by \cite[Cor.~5.5]{yamada:1974:the-schur-subgroup}, Turull's conjecture holds when $p=2$.

In two papers \cite{turull:2008:strengthening,turull:2013:strengthened-alperin-mckay} Turull showed his conjecture holds in the following cases: when $G$ is $p$-solvable, when $G$ is a sporadic simple group, when $\SL_n(\FF_q) \leq G \leq \GL_n(\FF_q)$ and $p \mid q$, and for blocks of cyclic defect. Our main result settles Turull's conjecture for all finite reductive groups at the defining prime.
\end{pa}

\begin{pa}
Before stating the result we introduce some conventions. Throughout, $\bG$ will be a connected reductive algebraic group defined over an algebraic closure $\FF = \overline{\FF_p}$ of the prime field. We assume $F : \bG \to \bG$ is a Frobenius root, meaning some power of $F$ is a Frobenius endomorphism, and we call the finite group $G = \bG^F$ a finite reductive group.

If $\bB \leq \bG$ is an $F$-stable Borel subgroup and $\bU \leq \bB$ is its unipotent radical then $U = \bU^F$ is a Sylow $p$-subgroup of $G$ and $B = \rN_G(U)$ is its normaliser. Instead of working with the set of $p'$-degree irreducible characters of $G$ we will work with its set of \emph{semisimple characters} $\Irr[\ss]{G}$, which are defined as in \cite[Def.~12.4.1]{digne-michel:2020:book}. Apart from a few exceptions discussed below, these are exactly the $p'$-degree irreducible characters. We refer to the main body of the text for any notation not yet defined.
\end{pa}

\begin{mthm}\label{thm:A}
Assume $G = \bG^F$ is a finite reductive group and $\bB \leq \bG$ is an $F$-stable Borel subgroup with unipotent radical $\bU \leq \bB$. There exists a bijection
\begin{equation*}
\Omega : \Irr[\ss]{G} \longrightarrow \Irr{B/{\Der(\bU)^F}}
\end{equation*}
such that for any $\chi \in \Irr[\ss]{G}$ the following hold:
\begin{enumerate}
	\item if $\mu \in \Irr{G/\rO^{p'}(G)}$ then $\Omega(\mu\chi) = \mu\Omega(\chi)$, where we inflate $\mu$ through the surjections $B \twoheadrightarrow G/\rO^{p'}(G) \twoheadleftarrow G$,
	\item if $\phi : \bG \to \bG$ is a bijective morphism of algebraic groups, such that $\phi(\bB) = \bB$ and $\phi F = F\phi$, then
	$\Omega(\chi\phi) = \Omega(\chi)\phi$,
    \item the central characters satisfy $\Res_{\rZ(G)}^{\rZ(B)}(\omega_{\Omega(\chi)}) = \omega_{\chi}$,
	\item if $\sigma \in \Gal(\QQ_p^{\ab}/\QQ_p)$ is a Galois automorphism then $\Omega(\sigma\chi) = \sigma\Omega(\chi)$ so we have an equality of character fields $\QQ_p(\Omega(\chi)) = \QQ_p(\chi)$,
	\item we have an equality of elements $[\chi]_{\QQ_p} = [\Omega(\chi)]_{\QQ_p}$ in the Brauer group $\Br{\QQ_p(\chi)}$, hence an equality of Schur indices $m_{\QQ_p}(\Omega(\chi)) = m_{\QQ_p}(\chi)$,
	\item the block of $\Omega(\chi)$ is the Brauer correspondent of the block of $\chi$,
	\item $\Omega(\chi)(1) \equiv \pm \chi(1) \pmod{p}$.
\end{enumerate}
\end{mthm}

\begin{pa}
We show in \cref{thm:no-exceptional} that the following are equivalent: $\Irr[\ss]{G}$ is the set of $p'$-degree irreducible characters of $G$, $\Der(U) = \Der(\bU)^F$, and $\Irr{B/{\Der(\bU)^F}}$ is the set of $p'$-degree irreducible characters of $B$. These conditions hold apart from the short list of groups found in \cref{pa:exceptional-components}. So, outside these exceptions, (iv) and (v) of this theorem establish Turull's conjecture for $G$. In fact, in \cref{sec:turull} we combine \cref{thm:A} with a separate treatment of the remaining exceptions to establish the following generalisation of \cite[Thm.~4.11]{turull:2008:strengthening}.
\end{pa}

\begin{mthm}\label{thm:turull}
Assume $G = \bG^F$ is a finite reductive group with Sylow $p$-subgroup $U \leq G$. If $\rO^{p'}(G) \leqslant H \leqslant G$ then there exists a bijection $\Omega : \Irr[p']{H} \to \Irr[p']{\rN_H(U)}$ satisfying (iii)--(vii) of \cref{thm:A} for all $\chi \in \Irr[p']{H}$.
\end{mthm}

\begin{pa}
Character bijections of this kind for groups of Lie type at the defining prime have a long history. Brunat \cite{brunat:2009:inductive-mckay} and Brunat--Himstedt \cite{brunat-himstedt:2011:equivariant-bijections} verified the inductive McKay condition of Isaacs--Malle--Navarro \cite{isaacs-malle-navarro:2007:reduction} for groups of non-simply laced or exceptional type.

Around the same time, Maslowski \cite{Maslowski} generalised Turull's construction of the bijection for $\SL_n(\FF_q)$ \cite[\S4]{turull:2008:strengthening} to the case where $\bG$ is simple and simply connected and $F$ is a Frobenius endomorphism. He left open the question of equivariance with respect to automorphisms, which is (ii) of \cref{thm:A}. Sp\"ath gave a way to resolve this issue and used Maslowski's work to prove the inductive McKay condition \cite{spath:2012:inductive-mckay-defining}. Building on Sp\"ath's approach Ruhstorfer \cite{ruhstorfer:2021:navarro-refinement} showed that Maslowski's bijection satisfies Navarro's conjecture, and even the inductive Galois--McKay condition. A few groups omitted from Ruhstorfer's work, such as the Suzuki and Ree groups, were handled by Johansson \cite{johansson:2022:inductive-mckay-navarro}.
\end{pa}

\begin{pa}
The proof of \cref{thm:A} is uniform: it proceeds entirely from general principles and involves no case-by-case considerations, either in the type of the root datum of $\bG$ or in the characters involved. Moreover, $F$ is allowed to be an arbitrary Frobenius root, so the Suzuki and Ree groups are treated on exactly the same footing.

We now outline the proof. Properties (vi) and (vii) are straightforward, so our focus is on finding a bijection satisfying (i)--(v). In \cref{sec:alvis-curtis} we use a result of Cabanes--Rickard to show that Alvis--Curtis duality gives a bijection $\Irr[\ss]{G} \to \Irr[\reg]{G}$ preserving (i)--(v), where $\Irr[\reg]{G}$ is the set of \emph{regular characters}, i.e., the irreducible constituents of Gelfand--Graev characters. It therefore remains to find a bijection $\Omega_{\reg} : \Irr[\reg]{G} \to \Irr{B/{\Der(\bU)^F}}$ satisfying (i)--(v).

Suppose first that $\rZ(\bG)$ is smooth and connected. Here our construction is close to Maslowski's, but where his parameterisation depends on dual fundamental weights constructed case by case, ours come from $W$-orbit sums, using a Chevalley-type description of $\FF[Y]^W$. This makes the construction compatible with all isogenies, including $F$. For general $\bG$ we pass through a regular embedding $\bG \leq \wt{\bG}$. Earlier constructions \cite{Maslowski,spath:2012:inductive-mckay-defining,ruhstorfer:2021:navarro-refinement} make a choice within each orbit of diagonal automorphisms and then extend by equivariance. We make no such choices: the bijection for $\wt{G}$ descends canonically to $G$ (\cref{lem:res-stabilisers}), and (ii) follows for all automorphisms.

To prove (v) we adapt Turull's argument from \cite{turull:2008:strengthening}, which expresses Brauer classes as cyclic algebras. The difficult case is when $\chi = \Res_G^H(\hat\chi)$ for some $\hat\chi \in \Irr{H}$ with $G \leq H \leq \wt{G}$, but $\QQ_p(\chi)$ is strictly smaller than $\QQ_p(\hat\chi)$. A Galois automorphism fixing $\chi$ then fixes $\hat\chi$ only up to a linear character of $H/G$. \Cref{thm:Brauer-class-descent} computes the Brauer class in this situation, and we apply it to both $\chi$ and $\Omega(\chi)$.
\end{pa}

\begin{pa}[Notation]
Throughout $\KK$ is a field of characteristic zero. We fix an algebraic closure $\overline{\KK}$ of $\KK$ and we denote by $\KK^{\ab} \subseteq \overline{\KK}$ the maximal abelian extension of $\KK$; the corresponding Galois group $\cG := \Gal(\KK^{\ab}/\KK)$ is abelian. The field $\KK^{\ab}$ is a splitting field for any finite group. We implicitly assume that a field extension $\LL/\KK$ has finite degree and $\LL \subseteq \KK^{\ab}$, so the extension is also Galois.

If $G$ is a finite group and $\LL/\KK$ is an extension then we denote by $\cf[\LL]{G}$ the $\LL$-vector space of class functions $G \to \LL$, which we extend linearly to $\LL G$ when convenient. The character of a finite dimensional $\LL G$-module $V$ is $\chi_V \in \cf[\LL]{G}$, given by $\chi_V(g) = \Tr(g \mid V)$, and $\Irr[\LL]{G} \subseteq \cf[\LL]{G}$ is the set of characters of the irreducible $\LL G$-modules.

We set $\Irr{G} := \Irr[\KK^{\ab}]{G}$, which is a basis of $\cf{G} := \cf[\KK^{\ab}]{G}$. As $\LL \subseteq \KK^{\ab}$ we have $\cf[\LL]{G} \subseteq \cf{G}$, and we denote by $[-,-]$ the usual inner product on $\cf{G}$. We denote by $\triv_G \in \Irr{G}$ the trivial character.

If $\chi \in \Irr{G}$ then the \emph{central character} of $\chi$ is the algebra homomorphism $\omega_{\chi} : \rZ(\KK^{\ab}G) \to \KK^{\ab}$ given by $\omega_{\chi}(z) = \chi(z)/\chi(1)$. Its restriction to $\rZ(G)$, which we also denote by $\omega_{\chi}$, is a linear character satisfying $\Res_{\rZ(G)}^G(\chi) = \chi(1)\omega_{\chi}$.
\end{pa}

\begin{acknowledgments}
We thank Lucas Ruhstorfer for pointing out Cabanes--Rickard's Theorem \cite{cabanes-rickard:2001:alvis-curtis} to us.
\end{acknowledgments}

\section{Brauer Groups and Characters}
\begin{pa}
Let $G$ be a finite group and let $\LL \subseteq \KK^{\ab}$ be a subfield. Assume $\sigma \in \cG$ and $\gamma \in \Aut(G)$ are automorphisms, then we obtain a ring automorphism $\alpha \in \Aut(\LL G)$ defined by $\alpha(cg) = \sigma(c)\gamma(g)$ for all $c \in \LL$ and $g \in G$. If $V$ is an $\LL G$-module then we denote by $\twist{\sigma\gamma}{V} = \twist{\gamma\sigma}{V}$ the $\LL G$-module equal to $V$ as an abelian group but with the action given by $(x,v) \mapsto \alpha^{-1}(x)v$ for all $x \in \LL G$ and $v \in V$.

If $f : U \to V$ is an $\LL G$-module homomorphism then the exact same function gives an $\LL G$-module homomorphism ${}^{\sigma\gamma}f : {}^{\sigma\gamma}U \to {}^{\sigma\gamma}V$. Moreover, $\chi_{{}^{\sigma\gamma}V} = {}^{\sigma\gamma}\chi_V$ for any $\LL G$-module $V$, where we write $\twist{\sigma\gamma}{\phi} = \twist{\gamma\sigma}{\phi} = \sigma\phi\gamma^{-1}$ for any $\phi \in \cf[\LL]{G}$. When $\gamma = 1$ we simply write ${}^{\sigma}\phi = \sigma\phi$.
\end{pa}

\begin{pa}
The Galois sum of $\chi \in \Irr{G}$ will be denoted by $\cG\chi = \sum_{\sigma \in \cG/\cG_{\chi}} \sigma\chi$, where $\cG_{\chi} \leqslant \cG$ is the stabiliser of $\chi$. The character field $\KK(\chi) = (\KK^{\ab})^{\cG_{\chi}}$ is the field obtained by adjoining $\chi(g)$ for all $g \in G$. We identify $\cG/\cG_{\chi}$ with $\Gal(\KK(\chi)/\KK)$, in which case $\cG\chi = \Tr_{\KK(\chi)/\KK}\circ\chi$. Similarly, if $\LL/\KK$ is an extension then $\cG/\cG_{\LL} \cong \Gal(\LL/\KK)$, where $\cG_{\LL} \leqslant \cG$ is the pointwise stabiliser of $\LL$.

Now let $N \lhd G$ be a normal subgroup. If $g \in G$ then we have an automorphism $\gamma \in \Aut(N)$ defined by $\gamma(x) = gxg^{-1}$ for all $x \in N$. When twisting $\LL N$-modules and their characters we write $\sigma g = g\sigma$ in place of $\sigma\gamma = \gamma\sigma$. This defines an action of $G\cG = G\times \cG$ on $\Irr{N}$.
\end{pa}

\begin{pa}
Let $\LL/\KK$ be an extension. We denote by $\Br{\LL}$, the \emph{Brauer group} of $\LL$, see \cite[\S1.16]{lin:2018:vol-I}, whose elements are equivalence classes of central simple $\LL$-algebras. There is a natural homomorphism $\Br{\KK} \to \Br{\LL}$ given by $[A] \mapsto [\LL\otimes_{\KK} A]$ whose kernel $\Br{\LL/\KK}$ is called the \emph{relative Brauer group}.

Assume $\chi \in \Irr{G}$ is an irreducible character of a finite group $G$ and $\LL/\KK$ is an extension with $\KK(\chi) \subseteq \LL$. We denote by
\begin{equation*}
    e_{\chi} = \frac{\chi(1)}{\abs{G}}\sum_{g \in G} \chi(g^{-1})g \in \LL G
\end{equation*}
the corresponding primitive central idempotent. If $M$ is an $\LL G$-module then $M_{\chi} := e_{\chi}M$ is the $\chi$-isotypic component of $M$. The character of $\LL G$ afforded by $M_{\chi}$ is a multiple of $\chi$. Assume $\sigma \in \cG$ and $\gamma \in \Aut(G)$. If $\alpha = \sigma\gamma$ then $\alpha^{-1}(e_{\chi}) = e_{\sigma^{-1}\chi\gamma}$ from which it follows that $({}^{\sigma\gamma}M)_{\chi} = {}^{\sigma\gamma}(M_{\sigma^{-1}\chi\gamma})$.

Now $e_{\cG\chi} = \sum_{\sigma \in \cG/\cG_{\chi}} e_{\sigma\chi} \in \rZ(\KK G)$ is a primitive central idempotent and $E_{\chi} := \KK Ge_{\cG\chi}$ is the corresponding Wedderburn component of $\KK G$. We have a $\KK$-algebra isomorphism $\KK(\chi) \to \rZ(E_{\chi})$ given by $c \mapsto \sum_{\sigma \in \cG/\cG_{\chi}} \sigma(c)e_{\sigma\chi}$ with inverse $z \mapsto \omega_{\chi}(z)$ because any $z = \sum_{\psi \in \Irr{G}} \omega_{\psi}(z)e_{\psi} \in \rZ(\KK^{\ab}G)$ can be expressed uniquely in terms of central characters. Thus, $E_{\chi}$ is a central simple $\KK(\chi)$-algebra and this gives an element
\begin{equation*}
    [\chi]_{\KK} := [E_{\chi}] \in \Br{\KK(\chi)}
\end{equation*}
in the Brauer group.

If $\KK(\chi) \subseteq \LL$ then $c \otimes x \mapsto cxe_{\chi}$ defines an isomorphism $\LL\otimes_{\KK(\chi)} E_{\chi} \to \LL Ge_{\chi}$ of central simple $\LL$-algebras, as it is surjective and both sides have dimension $\chi(1)^2$ over $\LL$. Hence, $[\chi]_{\LL}$ is the image of $[\chi]_{\KK}$ under the natural map $\Br{\KK(\chi)} \to \Br{\LL}$. In particular, $[\chi]_{\KK(\chi)} = [\chi]_{\KK}$.

If $V$ is an irreducible $\KK G$-module satisfying $e_{\cG\chi}V \neq 0$ then by Schur's Lemma $D_{\chi} := \End_{\KK G}(V)$ is a division algebra. We view $V$ as a $\KK(\chi)$-vector space via the isomorphism $\KK(\chi) \to \rZ(E_{\chi})$ above. The actions of $\KK G$ and $D_{\chi}$ on $V$ are then $\KK(\chi)$-linear, so $D_{\chi}$ is a $\KK(\chi)$-algebra. Note that this structure depends on $\chi$, and not just on $V$. By Wedderburn's Theorem $E_{\chi} \cong \Mat_n(D_{\chi}^{\opp})$ as $\KK(\chi)$-algebras, see \cite[Thm.~1.13.2]{lin:2018:vol-I}, where $n = \chi(1)/m_{\KK}(\chi)$, so 
\begin{equation}\label{eq:Brauer-equality}
[E_{\chi}] = -[D_{\chi}]  
\end{equation}
as elements of $\Br{\KK(\chi)}$.

We will denote by $m_{\KK}(\chi) \geq 1$ the \emph{Schur index} of $\chi$. It is characterised by the fact that $\chi_V = m_{\KK}(\chi)\cG\chi$, see \cite[Thm.~70.12(iii)]{curtis-reiner:2006:rep-theory-finite-groups}. If $\KK(\chi) \subseteq \LL$ then $\chi$ is afforded by an $\LL G$-module if and only if $m_{\LL}(\chi) = 1$, and any such module is absolutely irreducible.
\end{pa}

\begin{pa}\label{pa:ind-mult-1}
We will principally be interested in controlling $[\chi]_{\KK}$ when there exists a subgroup $U \leq G$ and an irreducible character $\eta \in \Irr{U}$ such that
\begin{equation*}
[\Ind_U^G(\eta),\chi] = 1.
\end{equation*}
We write $(U,\eta) \leq (G,\chi)$ to mean that $U\leq G$ are subgroups and $\eta\in \Irr{U}$ and $\chi \in \Irr{G}$ are irreducible characters satisfying $[\Ind_U^G(\eta),\chi] = 1$. If, in addition, $U \unlhd G$ is normal in $G$ then we write $(U,\eta) \unlhd (G,\chi)$.
\end{pa}

\begin{lem}\label{lem:unique-lie-under-over}
If $(U,\eta) \leq (G,\chi)$ and $U \leq X \leq G$ is a subgroup then there exists a unique $\zeta \in \Irr{X}$ such that
\begin{equation*}
(U,\eta) \leq (X,\zeta) \leq (G,\chi).
\end{equation*}
\end{lem}

\begin{proof}
Decomposing $\Ind_U^X(\eta)$ as a sum of irreducible characters we get
\begin{equation*}
1 
= 
[\Ind_U^G(\eta),\chi]
=
\sum_{\zeta \in \Irr{X}} [\Ind_U^X(\eta),\zeta][\Ind_X^G(\zeta),\chi].
\end{equation*}
\end{proof}

\begin{lem}\label{lem:Schur-index-going-up}
If $(U,\eta) \leq (G,\chi)$ and $\LL = \KK(\chi,\eta)$ then $[\chi]_{\LL} = [\eta]_{\LL}$ as elements of $\Br{\LL}$.
\end{lem}

\begin{proof}
Let $V$ be an irreducible $\LL G$-module affording $m_{\LL}(\chi)\chi$ and let $W$ be an irreducible $\LL U$-module affording $m_{\LL}(\eta)\eta$. We have an isomorphism
\begin{equation*}
    \KK^{\ab}\Hom_{\LL U}(W,V)
    \cong
    \Hom_{\KK^{\ab} U}(\KK^{\ab}W, \KK^{\ab}V)
\end{equation*}
where we consider $V$ as an $\LL U$-module by restriction. As $[\eta,\Res_U^G(\chi)] = 1$ the right hand side has dimension $m_{\LL}(\eta)m_{\LL}(\chi)$, and this must also be the dimension of $M := \Hom_{\LL U}(W,V)$.

Let $D_{\chi} = \End_{\LL G}(V)$ and $D_{\eta} = \End_{\LL U}(W)$. If $r = m_{\LL}(\eta)m_{\LL}(\chi)$ then we have a natural ring homomorphism
\begin{equation*}
    D_{\chi} \otimes_{\LL} D_{\eta}^{\opp} 
    \to 
    \End_{\LL}(M) \cong \Mat_r(\LL)
\end{equation*}
As $D_{\chi}\otimes_{\LL} D_{\eta}^{\opp}$ is a simple ring this map must be injective and so it is an isomorphism because both sides have the same dimension over $\LL$. Therefore, $[D_{\chi}] = [D_{\eta}]$ as elements of $\Br{\LL}$, so the statement follows from \cref{eq:Brauer-equality}.
\end{proof}

\section{Relative Brauer Groups of Cyclic Extensions}
\begin{pa}\label{pa:cyclic-field-ext}
To prove (v) of \cref{thm:A} we consider the relative Brauer group $\Br{\LL/\KK}$ for a cyclic extension $\LL/\KK$ of degree $n = [\LL:\KK]$. The main result of this section, \cref{thm:Brauer-class-descent}, is a slight generalisation of a result of Turull \cite{turull:2000:a-formula-for-calculating}.

If $a \in \KK^{\times}$ and $\sigma \in \cG$ satisfies $\langle \sigma\cG_{\LL}\rangle = \cG/\cG_{\LL} \cong \Gal(\LL/\KK)$ then we denote by $(\LL/\KK,\sigma,a)$ the cyclic algebra $A = \bigoplus_{i=0}^{n-1} \LL u^i$ where $uc = \sigma(c)u$ for all $c \in \LL$ and $u^n = a$. This is a central simple $\KK$-algebra and by \cite[Thms.~29.12, 30.3, 30.4]{reiner:2003:maximal-orders} we have a group isomorphism
\begin{equation*}
    \Br{\LL/\KK} 
    \to 
    \KK^{\times}/\rN_{\LL/\KK}(\LL^{\times}),
\end{equation*}
which sends $[(\LL/\KK,\sigma,a)]$ to $a\rN_{\LL/\KK}(\LL^{\times})$.
\end{pa}

\begin{pa}\label{pa:cyclic-ext-setting}
For the rest of this section $G$ is a finite group and $\chi \in \Irr{G}$ with $\KK(\chi) = \KK$. Let $\LL/\KK$ be a cyclic extension of degree $n = [\LL : \KK]$ such that $m_{\LL}(\chi) = 1$, and let $\sigma \in \cG$ be such that $\langle\sigma\cG_{\LL}\rangle = \cG/\cG_{\LL} \cong \Gal(\LL/\KK)$. By assumption there is an absolutely irreducible $\LL G$-module $V$ affording $\chi$ and as $\sigma\chi = \chi$ there is also an isomorphism $S : \twist{\sigma}{V} \to V$ satisfying $S^n = a\Id_V$ for some $a \in \LL^{\times}$ because $S^n$ is an $\LL G$-module homomorphism. In fact, $a \in \KK^{\times}$ because $S$ commutes with $S^n$.
\end{pa}

\begin{lem}\label{lem:cyclic-Brauer-elem}
In the setting of \cref{pa:cyclic-ext-setting} we have $[\chi]_{\KK} = [(\LL/\KK,\sigma,a^{-1})]$ as elements of $\Br{\KK}$.
\end{lem}

\begin{proof}
As a $\KK G$-module $V$ affords the character 
\begin{equation*}
\Tr_{\LL/\KK}\circ\chi = n\chi
\end{equation*}
which implies that $\End_{\KK G}(V)$ has $\KK$-dimension $[n\chi,n\chi] = n^2$. Moreover, $\{S^k \mid 0\leq k < n\} \subseteq \End_{\KK G}(V)$ is linearly independent over $\LL$ by Dedekind's Lemma. This implies that $\End_{\KK G}(V) = \bigoplus_{i=0}^{n-1} \LL S^i \cong (\LL/\KK,\sigma,a)$ is a cyclic algebra.

Now, if $m = m_{\KK}(\chi)$ is the Schur index then $\chi_0 = m\chi$ is the character of an irreducible $\KK G$-submodule, say $W \subseteq V$. Moreover, the character of $V$ is $n\chi = n\chi_0/m$. Therefore, 
\begin{equation*}
\Mat_{n/m}(D_{\chi}) \cong \End_{\KK G}(V)
\end{equation*}
so $[D_{\chi}] = [\End_{\KK G}(V)]$ as elements of $\Br{\KK}$. Hence, by \cref{eq:Brauer-equality} we have
\begin{equation*}
[\chi]_{\KK} = -[D_{\chi}] = -[(\LL/\KK,\sigma,a)] = [(\LL/\KK,\sigma,a^{-1})].
\end{equation*}
\end{proof}

\begin{pa}\label{pa:normaliser-setup}
We now return to the setting of \cref{pa:ind-mult-1}. In particular, we assume $G \unlhd \wt{G}$ and that the following hold:
\begin{enumerate}
    \item $(U,\eta) \leq (G,\chi)$, where $\chi = \Res_G^{\wt{G}}(\wt\chi)$ for some $\wt\chi \in \Irr{\wt{G}}$, and $m_{\LL}(\eta) = 1$, where $\LL = \KK(\eta)$,
    \item there exist $t \in \rN_{\wt{G}}(U)$ and $\sigma \in \cG_{\wt\chi}$ such that ${}^{t\sigma}\eta = \eta$ and $\langle \sigma\cG_{\LL}\rangle = \cG/\cG_{\LL} \cong \Gal(\LL/\KK)$,
    \item $\eta(1)$ is coprime to $n := [\LL:\KK]$.
\end{enumerate}
As $\sigma^n$ fixes $\LL \supseteq \KK(\eta)$ we have ${}^{t^n}\eta = \eta$, so $U \unlhd X := U\langle t^n\rangle$ and $X_{\eta} = X$. By \cref{lem:unique-lie-under-over} there is a unique extension $\hat\eta \in \Irr{X}$ of $\eta$ such that $(U,\eta) \unlhd (X,\hat\eta) \leq (\wt{G},\wt\chi)$, and we let $\delta = \det(\hat\eta)$.

In this article we only need the case where $\eta$ is linear, but the general case can also be applied to Kawanaka's generalised Gelfand--Graev characters \cite{kawanaka:1986:GGGRs}.

Our goal is to determine $[\chi]_{\KK}$. We first need a well-known result on determinants.
\end{pa}

\begin{lem}\label{lem:det-power-is-norm}
Assume $\EE$ is a field and $\sigma \in \Aut(\EE)$ has finite order $n$. If $V$ is a finite dimensional $\EE$-vector space and $f : {}^{\sigma}V \to V$ is an $\EE$-linear isomorphism then $\det(f^n) \in \rN_{\EE/\EE^{\sigma}}(\EE^{\times})$ is a norm.
\end{lem}

\begin{proof}
By Artin's theorem \cite[V, \S10, no.~6, Th.~3]{bourbaki:2003:algebra-II-4-7} the extension $\EE/\EE^{\sigma}$ is Galois with group $\langle\sigma\rangle$, so $\rN_{\EE/\EE^{\sigma}}(x) = \prod_{i=0}^{n-1}\sigma^i(x)$ for $x \in \EE$ by \cite[V, \S8, no.~3, (12)]{bourbaki:2003:algebra-II-4-7}. Let $M$ be the matrix of $f$, viewed as a $\sigma$-semilinear map $V \to V$, with respect to some basis $\cB \subseteq V$. The matrix of $f^n$ with respect to $\cB$ is $M\sigma(M)\cdots\sigma^{n-1}(M)$ so
\begin{equation*}
\det(f^n) = \prod_{i=0}^{n-1} \sigma^i(\det M) = \rN_{\EE/\EE^{\sigma}}(\det M).
\end{equation*}
\end{proof}

\begin{pa}
Let $\EE = \LL(\wt\chi)$. As $\sigma$ fixes $\KK(\wt\chi)$ and its restriction to $\LL$ generates $\Gal(\LL/\KK)$, restriction gives an isomorphism $\Gal(\EE/\KK(\wt\chi)) \to \Gal(\LL/\KK)$. Hence $\LL \cap \KK(\wt\chi) = \KK$ and $\sigma$ has order $n$ on $\EE$. As $[\Ind_U^{\wt{G}}(\eta),\wt\chi] = [\Ind_U^G(\eta),\chi] = 1$, \cref{lem:Schur-index-going-up} gives $m_{\LL}(\chi) = m_{\EE}(\wt\chi) = m_{\LL}(\eta) = 1$. Finally, as $\chi = \Res_G^{\wt{G}}(\wt\chi)$ is irreducible we have
\begin{equation*}
    1 = \frac{1}{\abs{G}}\sum_{h \in tG} \wt\chi(h)\wt\chi(h^{-1})
\end{equation*}
by \cite[Lem.~8.14(c)]{Isaacs}, so we may fix an element $h \in tG$ with $\wt\chi(h) \neq 0$.
\end{pa}

\begin{prop}\label{lem:descent-datum}
Assume conditions (i) and (ii) in \cref{pa:normaliser-setup} hold and let
$\wt{V}$ be an $\EE\wt{G}$-module affording $\wt\chi$. 
\begin{enumerate}
    \item There exists an $\LL G$-submodule $V \subseteq \wt{V}$ affording $\chi$ and an $\EE\wt{G}$-module isomorphism $S : {}^{\sigma}\wt{V} \to \wt{V}$ such that $S(V) = V$ and $S^n = a\Id_{\wt{V}}$ with $a \in \KK^{\times}$.
    \item If $\rho : \wt{G} \to \GL(\wt{V})$ is the representation afforded by $\wt{V}$ then $\wt\chi(h)^{-1}\rho(t)S$ restricts to an $\LL U$-module isomorphism $f_{\eta} : {}^{t\sigma}V_{\eta} \to V_{\eta}$ satisfying $f_{\eta}^n = a\wt\chi(h)^{-n}\rho(t^n)|_{V_{\eta}}$.
    \item The subspace $V_{\eta}$ is an $\LL$-form of $\wt{V}_{\eta}$, and $\wt{V}_{\eta}$ is an $\EE X$-submodule affording $\hat\eta$.
\end{enumerate}
\end{prop}

\begin{proof}
(i). Certainly there exists an $\LL G$-submodule $V \subseteq \wt{V}$ affording $\chi$. As $\wt{V}$ is absolutely irreducible we have
\begin{equation*}
\Hom_{\LL G}(V,\wt{V}) \cong \Hom_{\EE G}(\EE\otimes_{\LL} V,\wt{V}) \cong \EE
\end{equation*}
by Schur's Lemma. This means every $\LL G$-submodule of $\wt{V}$ isomorphic to $V$ is $\lambda V$ for some $\lambda \in \EE^{\times}$.

As $\sigma\wt\chi = \wt\chi$ there is an $\EE\wt{G}$-module isomorphism $S : {}^{\sigma}\wt{V} \to \wt{V}$ and the image $S(V)$ of $V$ is an $\LL G$-submodule affording $\sigma\chi = \chi$. Therefore, we may rescale $S$ so that $S(V) = V$. Then $S|_V : {}^{\sigma}V \to V$ is an isomorphism as in \cref{pa:cyclic-ext-setting}, so $S^n|_V = a\Id_V$ with $a \in \KK^{\times}$. Now, $S^n$ is $\EE$-linear and $\EE V = \wt{V}$, so we also have $S^n = a\Id_{\wt V}$.

(ii). The subspace $\rho(h)V$ is an $\LL G$-submodule affording ${}^h\chi = {}^t\chi = \chi$, so $\rho(h)V = \lambda V$ for some $\lambda \in \EE^{\times}$. The $\EE$-linear map $\lambda^{-1}\rho(h)$ preserves the $\LL$-form $V$, so taking traces shows that $\lambda^{-1}\wt\chi(h) \in \LL^{\times}$. In particular, writing $h = tg$ with $g \in G$ we see that
\begin{equation*}
\wt\chi(h)^{-1}\rho(t)
=
(\wt\chi(h)^{-1}\lambda)(\lambda^{-1}\rho(h))\rho(g^{-1})
\end{equation*}
preserves $V$, hence so does $f = \wt{\chi}(h)^{-1}\rho(t)S$. The map $f$ is $\sigma$-semilinear and $f\rho(u) = \rho({}^tu)f$ for all $u \in U$ so $f(V_{\eta}) = V_{{}^{t\sigma}\eta} = V_{\eta}$. As $\wt\chi(h) \in \KK(\wt\chi)$ is fixed by $\sigma$, and $S$ commutes with $\rho(t)$, we get $f^n = \wt\chi(h)^{-n}\rho(t^n)S^n = a\wt\chi(h)^{-n}\rho(t^n)$, so $f_{\eta} = f|_{V_{\eta}}$ is as claimed.

(iii). As $[\Res_U^G(\chi),\eta] = 1$ the subspace $V_{\eta}$ is an $\LL$-form of $\wt{V}_{\eta}$ of dimension $\eta(1)$. As ${}^{t^n}\eta = \eta$ the group $X$ acts on $\wt V_{\eta}$, affording an extension of $\eta$ lying under $\wt\chi$, which must be $\hat\eta$.
\end{proof}

\begin{thm}\label{thm:Brauer-class-descent}
Assume the conditions of \cref{pa:normaliser-setup} hold and let $k \in \ZZ$ be such that $k\eta(1) \equiv 1 \pmod{n}$. Then $b := \delta(t^n)\wt\chi(h)^{-n\eta(1)} \in \KK^{\times}$ and $[\chi]_{\KK} = [(\LL/\KK,\sigma,b^k)]$ as elements of $\Br{\KK}$.
\end{thm}

\begin{proof}
Let $V$, $S$, $a$ and $f_{\eta}$ be as in \cref{lem:descent-datum}. As $S|_V : {}^{\sigma}V \to V$ is an $\LL G$-module isomorphism with $(S|_V)^n = a\Id_V$, \cref{lem:cyclic-Brauer-elem} gives $[\chi]_{\KK} = [(\LL/\KK,\sigma,a^{-1})]$. By \cref{lem:descent-datum}(ii) and (iii) we have $f_{\eta}^n = a\wt\chi(h)^{-n}\rho(t^n)|_{V_{\eta}}$, and $V_{\eta}$ is an $\LL$-form of $\wt{V}_{\eta}$, on which $X$ acts affording $\hat\eta$. Taking determinants and applying \cref{lem:det-power-is-norm} we get
\begin{equation*}
a^{\eta(1)}b = a^{\eta(1)}\wt\chi(h)^{-n\eta(1)}\delta(t^n) = \det(f_{\eta}^n) \in \rN_{\LL/\KK}(\LL^{\times}).
\end{equation*}
In particular, $b \in \KK^{\times}$. As the exponent of $\KK^{\times}/\rN_{\LL/\KK}(\LL^{\times})$ divides $n$ by \cite[V, \S8, no.~3, (9)]{bourbaki:2003:algebra-II-4-7}, we have $a \equiv a^{k\eta(1)} \equiv b^{-k}$ modulo $\rN_{\LL/\KK}(\LL^{\times})$, and the statement follows.
\end{proof}

\begin{rem}\label{rem:Brauer-class-normaliser}
Suppose $t \in G$, e.g., $\wt{G} = G$. Then $\wt\chi(h) = \chi(h) \in \KK^{\times}$, so $\wt\chi(h)^{-n\eta(1)} = \rN_{\LL/\KK}(\wt\chi(h)^{-\eta(1)})$ is a norm. Hence, in this case \cref{thm:Brauer-class-descent} states that $\delta(t^n) \in \KK^{\times}$ and
\begin{equation*}
[\chi]_{\KK} = [(\LL/\KK,\sigma,\delta(t^n)^k)].
\end{equation*}
This can be seen more directly. If $V$ is an $\LL G$-module affording $\chi$, with corresponding representation $\rho$ and with $S$ and $a$ as in \cref{pa:cyclic-ext-setting}, then $\rho(t)$ preserves $V$, so one can apply \cref{lem:det-power-is-norm} to the restriction of $\rho(t)S$ to $V_{\eta}$, whose $n$th power is $a\rho(t^n)|_{V_{\eta}}$. The factor $\wt\chi(h)^{-n\eta(1)}$ is only needed because $\rho(t)$ need not preserve an $\LL$-form of $\wt{V}$ when $t \notin G$.
\end{rem}

\section{Alvis--Curtis Duality and Brauer Classes}\label{sec:alvis-curtis}
\begin{pa}
From now on $G = \bG^F$ is a finite reductive group as in the introduction. We assume fixed an $F$-stable Borel subgroup $\bB^+ \leqslant \bG$ and an $F$-stable maximal torus $\bT \leqslant \bB^+$. With respect to this pair we introduce the following standard notation:
\begin{itemize}[itemsep=0pt]
    \item the character group $X(\bT)$ and cocharacter group $Y(\bT)$ of $\bT$,
    \item the canonical perfect pairing $\iprod{-}{-} : X(\bT)\times
    Y(\bT) \to \ZZ$,
    \item the set of roots $\Phi \subseteq X(\bT)$, positive roots $\Phi^+ \subseteq \Phi$, and simple roots $\Delta \subseteq \Phi^+$,
    \item the set of coroots $\wc\Phi \subseteq Y(\bT)$ and the bijection $\Phi \to \wc\Phi$, denoted by $\alpha \mapsto \wc\alpha$,
    \item the subgroups $Q \subseteq X(\bT)$ and $\wc{Q} \subseteq Y(\bT)$ generated by $\Phi$ and $\wc\Phi$ respectively,
    \item the Weyl group $W = \rN_{\bG}(\bT)/\bT$,
    \item the \emph{opposite} Borel subgroup $\bB \leqslant \bG$, corresponding to the roots $-\Phi^+$, 
    \item the unipotent radical $\bU $ of $\bB$.
\end{itemize}
In the following we denote the $F$-fixed points of an $F$-stable closed subgroup written in bold by the corresponding roman letter, so $B = \bB^F$, $T = \bT^F$, $U = \bU^F$, and so on. Note that $\rZ(G) = \rZ(\bG)^F$ by \cite[Prop.~12.2.17]{digne-michel:2020:book}.
\end{pa}

\begin{pa}
For background on module categories we refer to \cite{lin:2018:vol-I}. We regard any $\KK G$-module as a complex concentrated in degree $0$ of the bounded derived category $\DMod{G}$ of finitely generated $\KK G$-modules, so that $\Hom_{\DMod{G}}(V,W) = \Hom_{\KK G}(V,W)$. As $\KK G$ is semisimple, every $M \in \DMod{G}$ is isomorphic to the direct sum of its shifted homology groups \cite[Prop.~1.18.15]{lin:2018:vol-I}, so every indecomposable object of $\DMod{G}$ is a shift of a simple module. If $M \in \DMod{G}$ then $\chi_M = \sum_{i}(-1)^i\chi_{M_i}$ is its character.

As in \cite[Def.~7.2.1]{digne-michel:2020:book} we write
\begin{equation*}
D_{\bG} = \sum_{\bP \supseteq \bB}(-1)^{r(\bP)}R_{\bL}^{\bG}\circ{}^*R_{\bL}^{\bG}    
\end{equation*}
for the Alvis--Curtis duality $\cf{G} \to \cf{G}$. Here $\bP$ runs over the $F$-stable parabolic subgroups containing $\bB$, $\bP = \bV\rtimes\bL$ is the Levi decomposition with $\bT \leqslant \bL$, $r(\bP)$ is the semisimple $F$-rank of $\bP$ \cite[Def.~7.1.10]{digne-michel:2020:book}, and both $R_{\bL}^{\bG}$ and ${}^*R_{\bL}^{\bG}$ denote Harish-Chandra induction and restriction as in \cite[Def.~5.1.7]{digne-michel:2020:book}.

Cabanes--Rickard \cite{cabanes-rickard:2001:alvis-curtis}, see also \cite[Def.~4.17]{cabanes-enguehard:2004:rep-theory-finite-reductive-groups}, construct a complex $X_{\bG}$ of $(\KK G,\KK G)$-bimodules, whose terms are of the form $\KK Ge_V\otimes_{\KK L}e_V\KK G$ with $e_V = e_{\triv_V}$, satisfying $\chi_{\tensor[\KK G]{X_{\bG}}{V}} = D_{\bG}(\chi_V)$ for every $\KK G$-module $V$. By \cite[Thm.~4.18]{cabanes-enguehard:2004:rep-theory-finite-reductive-groups}, which applies to any finite group with a strongly split $BN$-pair, it is a two-sided tilting complex.
\end{pa}

\begin{thm}\label{thm:alvis-curtis}
If $\chi \in \Irr{G}$ and $\chi^* := \pm D_{\bG}(\chi) \in \Irr{G}$ then $(\sigma\chi)^* = \sigma\chi^*$ for all $\sigma \in \cG$. In particular, $\KK(\chi) = \KK(\chi^*)$. Moreover, $[\chi]_{\KK} = [\chi^*]_{\KK}$ in $\Br{\KK(\chi)}$.
\end{thm}

\begin{proof}
The complex $X_{\bG}$ is obtained by extension of scalars from a complex of $\ZZ[1/p]G$-bimodules \cite[Def.~4.17]{cabanes-enguehard:2004:rep-theory-finite-reductive-groups}, so $D_{\bG}$ commutes with $\cG$. This gives the first statement and hence $\KK(\chi) = \KK(\chi^*)$. As $[\chi]_{\KK} = [\chi]_{\KK(\chi)}$, and similarly for $\chi^*$, we may replace $\KK$ by $\KK(\chi)$ and so assume that $\KK(\chi) = \KK(\chi^*) = \KK$.

Let $\cF = \tensor[\KK G]{X_{\bG}}{-}$ and let $S$ be a simple $\KK G$-module affording $m_{\KK}(\chi)\chi$. As $\cF$ is an equivalence, $\cF(S) \cong T[i]$ for a simple $\KK G$-module $T$ and some $i \in \ZZ$. The character of $\cF(S)$ is $D_{\bG}(\chi_S) = \pm m_{\KK}(\chi)\chi^*$, so $T$ affords $m_{\KK}(\chi)\chi^*$. As $\cF$ is $\KK$-linear and fully faithful it induces an isomorphism of $\KK$-algebras
\begin{equation*}
D_{\chi} = \End_{\KK G}(S) \cong \End_{\KK G}(T) = D_{\chi^*},
\end{equation*}
so the statement follows from \cref{eq:Brauer-equality}.
\end{proof}

\begin{pa}
As $\cF$ is an equivalence, for each $\chi \in \Irr{G}$ there is a unique $\chi^* \in \Irr{G}$ with $D_{\bG}(\chi) = \pm\chi^*$, and $\chi \mapsto \chi^*$ is a permutation of $\Irr{G}$. We say $\psi \in \Irr{G}$ is \emph{regular} if it is a constituent of a Gelfand--Graev character of $G$, see \cref{pa:gelfand-graev}, and $\chi \in \Irr{G}$ is \emph{semisimple} if $\chi^*$ is regular. Denoting these sets by $\Irr[\reg]{G}$ and $\Irr[\ss]{G}$, we obtain a bijection $\Irr[\ss]{G} \to \Irr[\reg]{G}$ given by $\chi \mapsto \chi^*$.
\end{pa}

\begin{prop}\label{prop:reduction-to-regular}
If $\Omega_{\reg} : \Irr[\reg]{G} \to \Irr{B/{\Der(\bU)^F}}$ is a bijection satisfying (i)--(v) of \cref{thm:A}, with $\Omega_{\reg}$ in place of $\Omega$ and $\chi \in \Irr[\reg]{G}$, then $\Omega(\chi) := \Omega_{\reg}(\chi^*)$ defines a bijection $\Omega : \Irr[\ss]{G} \to \Irr{B/{\Der(\bU)^F}}$ satisfying (i)--(v) of \cref{thm:A}.
\end{prop}

\begin{proof}
Recall that if $M$ is a $\KK^{\ab}G$-module then $R_{\bL}^{\bG}({}^*R_{\bL}^{\bG}(\chi_M)) = \Ind_P^G(\chi_{e_VM})$, where $P = \bP^F$ acts on the $V$-invariants $e_VM$ of $M$. In particular, $R_{\bL}^{\bG}\circ{}^*R_{\bL}^{\bG}$ depends only on $\bP$.

(i). As $V \leqslant U \leqslant \rO^{p'}(G)$, the character $\mu$ is trivial on $V$, so $\mu R_{\bL}^{\bG}({}^*R_{\bL}^{\bG}(\chi)) = R_{\bL}^{\bG}({}^*R_{\bL}^{\bG}(\mu\chi))$. Hence $(\mu\chi)^* = \mu\chi^*$.

(ii). As $\phi(\bB) = \bB$ and $\phi F = F\phi$, the morphism $\phi$ permutes the $F$-stable parabolic subgroups $\bP \geqslant \bB$, preserving $r(\bP)$. As $R_{\bL}^{\bG}\circ{}^*R_{\bL}^{\bG}$ depends only on $\bP$, it follows that $D_{\bG}(\chi\phi) = D_{\bG}(\chi)\phi$. Hence $(\chi\phi)^* = \chi^*\phi$.

(iii). As $\rZ(G) \leqslant L$ is central, every constituent of $R_{\bL}^{\bG}({}^*R_{\bL}^{\bG}(\chi))$ lies over the same character of $\rZ(G)$ as $\chi$, hence so does $\chi^*$.

(iv) and (v). These follow from \cref{thm:alvis-curtis} with $\KK = \QQ_p$.
\end{proof}

\section{Gelfand--Graev Characters}\label{sec:unipotent}
\begin{pa}\label{pa:linear-Frob}
We begin with a few basic facts about $\FF_q$-forms of $\FF$-vector spaces. Let $q$ be a power of $p$ and let $F_q : \FF \to \FF$ be the Frobenius endomorphism defined by $F_q(a) = a^q$ for all $a \in \FF$. Recall that if $V$ is an $\FF$-vector space then $F : V \to V$ is a Frobenius endomorphism if: $F$ is an isomorphism of $\ZZ$-modules, $V = \bigcup_{r > 0} V^{F^r}$, where $V^{F^r} = \{v \in V \mid F^r(v) = v\}$, and $F(cv) = F_q(c)F(v)$ for any $v \in V$ and $c \in \FF$. This is the same as equipping $V$ with a continuous semilinear action of $\Gal(\FF/\FF_q)$.

In this setting $V^F$ is an $\FF_q$-form of $V$. That is, the natural product map $\FF\otimes_{\FF_q} V^F \to V$ is an $\FF$-linear isomorphism, see \cite[Prop.~11.1.6]{springer:2009:linear-algebraic-groups}.
\end{pa}

\begin{lem}\label{lem:Frob-duality}
Let $V$ be a finite dimensional $\FF$-vector space with a Frobenius endomorphism $F$ as in \cref{pa:linear-Frob}. Let $V^* = \Hom_{\FF}(V,\FF)$ be the dual space, and for $\phi \in V^*$ let ${}^F\phi = F_q\circ\phi\circ F^{-1} \in V^*$. Then the map
\begin{equation*}
(V^*)^F \to \Hom(V^F,\FF_p^+),
\qquad
\phi \mapsto \Tr_{\FF_q/\FF_p}\circ\phi|_{V^F},
\end{equation*}
is an isomorphism of $\FF_p$-vector spaces.
\end{lem}

\begin{proof}
Let $\phi \in V^*$. For $v \in V^F$ we have $({}^F\phi)(v) = \phi(v)^q$. Choose an $\FF_q$-basis of $V^F$. By \cref{pa:linear-Frob} it is also an $\FF$-basis of $V$. Hence, ${}^F\phi = \phi$ if and only if $\phi(V^F) \subseteq \FF_q$. So, restriction gives an isomorphism $(V^*)^F \to \Hom_{\FF_q}(V^F,\FF_q)$.

Composing with $\Tr_{\FF_q/\FF_p}$ gives an isomorphism $\Hom_{\FF_q}(V^F,\FF_q) \to \Hom_{\FF_p}(V^F,\FF_p)$, because the trace form of the separable extension $\FF_q/\FF_p$ is nondegenerate, see \cite[V, \S8, no.~2]{bourbaki:2003:algebra-II-4-7}. Finally, homomorphisms $V^F \to \FF_p^+$ are the same as $\FF_p$-linear maps.
\end{proof}

\begin{pa}
If $\bH$ is an algebraic group then we denote by $\cA(\bH) \subseteq A[\bH]$ the subspace of its coordinate ring whose elements are group homomorphisms $\bH \to \GG_a$ to the additive group. For example, $A[\GG_a] \cong \FF[t]$ is a polynomial algebra in one variable and $\cA(\GG_a)$ is the subspace spanned by $\{t^{p^k} \mid k \geq 0$ is an integer$\}$.

Recall that $\bU$ is the unipotent radical of the Borel subgroup determined by the negative roots. Let $\Ab(\bU) := \bU/{\Der(\bU)}$ be the abelianisation of $\bU$, where $\Der(\bU) \lhd \bU$ is the derived subgroup. Composition with the quotient map $\bU \to \Ab(\bU)$ gives an $\FF$-linear isomorphism $\cA(\Ab(\bU)) \to \cA(\bU)$ and we will tacitly identify the two spaces in this way.

For each simple root $\alpha \in \Delta$ we choose a closed embedding of algebraic groups $y_{\alpha} : \GG_a \to \bU$ such that ${}^ty_{\alpha}(a) = y_{\alpha}(\alpha(t^{-1})a)$ for all $(t,a) \in \bT\times\GG_a$. We set $\bar{y}_{\alpha}(c) = y_{\alpha}(c)\Der(\bU)$. If $\Delta = \{\alpha_1,\dots,\alpha_n\}$ then by \cite[Prop.~12.2.5]{digne-michel:2020:book} we have an isomorphism of algebraic groups
\begin{equation}\label{eq:iso-abelianisation}
\begin{aligned}
\GG_a^n &\to \Ab(\bU)\\
(a_1,\dots,a_n) &\mapsto \bar{y}_{\alpha_1}(a_1)\cdots \bar{y}_{\alpha_n}(a_n).
\end{aligned}
\end{equation}

Via this isomorphism $\Ab(\bU)$ naturally inherits the structure of an $\FF$-vector space, which we write additively. For each $\alpha \in \Delta$ we let $V_{\alpha} = \bar{y}_{\alpha}(\FF)$, so that $\Ab(\bU) = V_{\alpha_1}\oplus\cdots\oplus V_{\alpha_n}$. If $v \in \Ab(\bU)$ then we write $v = v_{\alpha_1}+\cdots + v_{\alpha_n}$ with $v_{\alpha} \in V_{\alpha}$.
\end{pa}

\begin{pa}
There is a natural linear action of $\bB = \rN_{\bG}(\bU)$ on $A[\bU]$ given by $({}^xf)(u) = f({}^{x^{-1}}u)$. The subspace $\cA(\bU)$ is a $\bB$-submodule.  Consider the cocharacter $\wc\rho := \sum_{\alpha \in \Phi^+} \wc\alpha \in Y(\bT)$, which satisfies $\langle\alpha,\wc\rho\rangle = 2$ for all simple roots $\alpha \in \Delta$, see \cite[VI, \S1, no.~10, Prop.~29]{bourbaki:2002:lie-groups-ch-4-6}. If $c \in \GG_m$ then ${}^{\wc\rho(c)}v = c^{-2}v$ for all $v \in \Ab(\bU)$. As $\wc\rho(\GG_m) \leq \bB$, the space $\cA(\bU)$ is a $\GG_m$-module, so $\cA(\bU) = \bigoplus_{k \in \ZZ} \cA(\bU,k)$ is a direct sum of weight spaces
\begin{equation*}
\cA(\bU,k) 
= 
\{\eta \in \cA(\bU) \mid {}^{\wc\rho(c)}\eta = c^k\eta\text{ for all }c \in \GG_m\}.
\end{equation*}
Under our identification $\cA(\bU) = \cA(\Ab(\bU))$, the weight space $\cA(\bU,2)$ is the dual space of $\Ab(\bU)$.
\end{pa}

\begin{pa}\label{pa:F-action}
There is a permutation $\rho : \Delta \to \Delta$ and a function $q_F : \Delta \to \NN$ such that $\rho(\alpha)F = q_F(\alpha)\alpha$ for all $\alpha \in \Delta$. Moreover, each $q_F(\alpha)$ is a power of $p$. We write $\Delta/\rho$ for the set of $\rho$-orbits, and for $\cO \in \Delta/\rho$ we set $q_{\cO} = \prod_{\alpha \in \cO}q_F(\alpha)$. We identify a subset of $\Delta/\rho$ with the union of its orbits, so that writing $I \subseteq \Delta/\rho$ means $I \subseteq \Delta$ is $\rho$-stable, and we then write $\abs{I/\rho}$ for the number of $\rho$-orbits in $I$. If $\alpha \in \Delta$ then 
\begin{equation*}
F(y_{\alpha}(a)) = y_{\rho(\alpha)}(d_{\alpha}a^{q_F(\alpha)})
\end{equation*}
for some $d_{\alpha} \in \GG_m$ and from this one checks that
\begin{equation}\label{eq:Fq-semilinear-Steinberg}
    F(cv_{\alpha}) = F_{q_F(\alpha)}(c)F(v_{\alpha})
\end{equation}
for all $c \in \FF$ and $v \in \Ab(\bU)$. Now, for $\eta \in \cA(\bU,2)$ we define ${}^F\eta \in \cA(\bU,2)$ by setting
\begin{equation*}
    ({}^F\eta)(v) = \sum_{\alpha \in \Delta} F_{q_F(\alpha)}(\eta(F^{-1}(v_{\rho(\alpha)})))
\end{equation*}
for all $v \in \Ab(\bU)$. Note that ${}^F\eta \in \cA(\bU,2)$ by \cref{eq:Fq-semilinear-Steinberg}.
\end{pa}

\begin{prop}\label{prop:lin-chars-geo-lift}
For each $\cO \in \Delta/\rho$ fix $\alpha_{\cO} \in \cO$. Then we have an $\FF_p$-linear isomorphism $\cA(\bU,2)^F \to \Hom(\Ab(\bU)^F,\FF_p^+)$ given by $\eta \mapsto \eta^{\natural}$, where 
\begin{equation*}
\eta^{\natural}(v) = \sum_{\cO} \Tr_{\FF_{q_{\cO}}/\FF_p}(\eta(v_{\alpha_{\cO}}))
\end{equation*}
for all $v \in \Ab(\bU)^F$. This does not depend on the choice of the $\alpha_{\cO}$.
\end{prop}

\begin{proof}
Everything decomposes along the $\rho$-orbits, so we may assume $\Delta = \cO$ is a single orbit of size $d$. Let $\alpha = \alpha_{\cO}$. By \cref{eq:Fq-semilinear-Steinberg} we have $F^d(cv) = F_{q_{\cO}}(c)F^d(v)$ for all $c \in \FF$ and $v \in V_{\alpha}$. As some power of $F$ is a Frobenius endomorphism, $F^d|_{V_{\alpha}}$ is a Frobenius endomorphism of $V_{\alpha}$ as in \cref{pa:linear-Frob}, with $q_{\cO}$ in place of $q$.

As $F$ maps $V_{\beta}$ onto $V_{\rho(\beta)}$, the map $v \mapsto v_{\alpha}$ is an isomorphism $\pi_{\alpha} : \Ab(\bU)^F \to V_{\alpha}^{F^d}$. By definition, $\eta \in \cA(\bU,2)^F$ if and only if $\eta(F(w)) = F_{q_F(\beta)}(\eta(w))$ for all $\beta \in \Delta$ and $w \in V_{\beta}$. Hence such an $\eta$ is determined by $\eta|_{V_{\alpha}}$, which lies in $(V_{\alpha}^*)^{F^d}$, defined as in \cref{lem:Frob-duality} with respect to $F^d|_{V_{\alpha}}$, and conversely, by \cref{eq:Fq-semilinear-Steinberg}, any $\phi \in (V_{\alpha}^*)^{F^d}$ extends uniquely to some $\eta \in \cA(\bU,2)^F$. We thus have a commutative diagram
\begin{equation*}
\begin{tikzcd}[column sep=7em, row sep=3.5em]
    \cA(\bU,2)^F
        \ar[r, "\eta \mapsto \eta^{\natural}"]
        \ar[d, "\eta \mapsto \eta|_{V_{\alpha}}"']
&
    \Hom(\Ab(\bU)^F,\FF_p^+)
        \ar[d, "\theta \mapsto \theta\circ\pi_{\alpha}^{-1}"]
\\
    (V_{\alpha}^*)^{F^d}
        \ar[r, "\phi \mapsto \Tr_{\FF_{q_{\cO}}/\FF_p}\circ\phi|_{V_{\alpha}^{F^d}}"']
&
    \Hom(V_{\alpha}^{F^d},\FF_p^+)
\end{tikzcd}
\end{equation*}
whose vertical maps are isomorphisms. The bottom map is an isomorphism by \cref{lem:Frob-duality}, so the top map is also.

If $v \in \Ab(\bU)^F$ and $\eta \in \cA(\bU,2)^F$ then $\eta(v_{\rho(\beta)}) = F_{q_F(\beta)}(\eta(v_{\beta}))$, so the elements $\eta(v_{\beta})$, with $\beta \in \cO$, are conjugate under $\Gal(\FF_{q_{\cO}}/\FF_p)$ and have the same trace.
\end{proof}

\begin{pa}
We fix a non-trivial character $\psi_0 \in \Irr{\FF_p^+}$. Composing with $\psi_0$ gives a bijection $\Hom(\Ab(\bU)^F,\FF_p^+) \to \Irr{\Ab(\bU)^F}$. Therefore, by \cref{prop:lin-chars-geo-lift}, we have a bijection
\begin{equation*}
\begin{aligned}
\cA(\bU,2)^F &\to \Irr{\Ab(\bU)^F}\\
\eta &\mapsto \eta^{\vee} := \psi_0 \circ \eta^{\natural}.
\end{aligned}
\end{equation*}

In \cite[Def.~12.3.1]{digne-michel:2020:book} the authors introduce the notion of a \emph{regular} character of $U$. We start by defining regular elements of $\cA(\bU)$ and then show in \cref{prop:reg-compatible} that these notions are compatible with the map in \cref{prop:lin-chars-geo-lift}. Note that the action of $\bB$ on $\cA(\bU)$ factors through $\bB/\bU \cong \bT$. If $\bB_{\eta}$ is the stabiliser of $\eta \in \cA(\bU)$ in $\bB$ then $\bB_{\eta} = \bU \rtimes \bT_{\eta}$, where $\bT_{\eta} = \bT \cap \bB_{\eta}$. With this we have the following analogue of \cite[Prop.~12.2.2]{digne-michel:2020:book} for $\cA(\bU)$.
\end{pa}

\begin{prop}\label{prop:reg-homs}
For any $\eta \in \cA(\bU)$ the following are equivalent:
\begin{enumerate}
    \item $\dim(\bB_{\eta}) \leqslant \dim(\bB_{\xi})$ for any $\xi \in \cA(\bU)$,
    \item $\bT_{\eta} = \rZ(\bG)$,
    \item $\eta y_{\alpha} \neq 0$ for all $\alpha \in \Delta$.
\end{enumerate}
\end{prop}

\begin{proof}
(ii) $\Rightarrow$ (i). This is clear because $\bB_{\eta} = \bU\rZ(\bG)
\leqslant \bB_{\xi}$ for any $\xi \in \cA(\bU)$.

(iii) $\Rightarrow$ (ii). If $t \in \bT_{\eta}$ then we have a homomorphism of
algebraic groups $\phi_{\alpha} : \GG_a \to \GG_a$ defined by $\phi_{\alpha}(c)
= (\alpha(t)-1)c$ for all $\alpha \in \Delta$ and $c \in \GG_a$. The image of
$\phi_{\alpha}$ is contained in the kernel of $\eta \circ y_{\alpha}$, which
must be finite. However, as $\GG_a$ is connected so is the image of
$\phi_{\alpha}$, so $\phi_{\alpha}$ is the zero homomorphism. In particular,
$\alpha(t) = 1$ for all $\alpha \in \Delta$, hence $t \in \rZ(\bG)$.

(i) $\Rightarrow$ (iii). There clearly exists an element of $\cA(\bU)$
satisfying (iii) so $\dim(\bT_{\eta}) = \dim(\rZ(\bG))$.
Assume for a contradiction that $\eta \circ y_{\alpha} = 0$ for some $\alpha \in
\Delta$. Then $\bT_{\eta}$ contains $\bS = \bigcap_{\beta \in
\Delta\setminus\{\alpha\}} \Ker(\beta)$. Applying \cite[\S16.2,
Lem.~C]{humphreys:1975:LAG} to $\Delta$ we see that the homomorphism
$\alpha|_{\bS} : \bS \to \GG_m$ is surjective. Moreover, its kernel is
$\rZ(\bG)$ so $\dim(\bS) = \dim(\rZ(\bG))+1$, contradicting $\dim(\bT_{\eta}) = \dim(\rZ(\bG))$.
\end{proof}

\begin{definition}
We say $\eta \in \cA(\bU)$ is \emph{regular} if it satisfies any of
the equivalent conditions of \cref{prop:reg-homs}.
\end{definition}

\begin{prop}\label{prop:reg-compatible}
An element $\eta \in \cA(\bU,2)^F$ is regular if and only if the inflation of $\eta^{\vee}$ to $U$ is regular in the sense of \cite[Def.~12.3.1]{digne-michel:2020:book}.
\end{prop}

\begin{proof}
As $\Der(\bU)$ is connected, the Lang--Steinberg theorem shows that $U \to \Ab(\bU)^F$ is surjective with kernel $\Der(\bU)^F$. For each $\cO \in \Delta/\rho$ let $V_{\cO} = \bigoplus_{\beta \in \cO} V_{\beta}$. By definition, the inflation of $\eta^{\vee}$ is regular if and only if $\eta^{\vee}|_{V_{\cO}^F}$ is non-trivial for every $\cO$.

Fix $\cO$ of size $d$ and let $\alpha \in \cO$. As in the proof of \cref{prop:lin-chars-geo-lift}, $v \mapsto v_{\alpha}$ is an isomorphism $\pi_{\alpha} : V_{\cO}^F \to V_{\alpha}^{F^d}$ and $\eta^{\natural}|_{V_{\cO}^F} = \Tr_{\FF_{q_{\cO}}/\FF_p}\circ\eta|_{V_{\alpha}^{F^d}}\circ\pi_{\alpha}$. As $\psi_0$ is injective, $\eta^{\vee}|_{V_{\cO}^F}$ is trivial if and only if $\eta^{\natural}|_{V_{\cO}^F} = 0$, which by \cref{lem:Frob-duality} holds if and only if $\eta|_{V_{\alpha}} = 0$. As $\eta(F(w)) = F_{q_F(\beta)}(\eta(w))$ for all $\beta \in \Delta$ and $w \in V_{\beta}$, and $F$ maps $V_{\beta}$ onto $V_{\rho(\beta)}$, this holds if and only if $\eta\circ y_{\beta} = 0$ for all $\beta \in \cO$. The statement now follows from \cref{prop:reg-homs}(iii).
\end{proof}

\begin{pa}\label{pa:B-orbits}
Suppose $\eta \in \cA(\bU,2)$ is regular. For each subset $I \subseteq \Delta$ we denote by $\eta_I \in \cA(\bU,2)$ the unique homomorphism satisfying
\begin{equation*}
\eta_Iy_{\alpha}
= 
\begin{cases}
\eta y_{\alpha} &\text{if }\alpha \in I,\\
0&\text{if }\alpha \in \Delta\setminus I.
\end{cases}
\end{equation*}
The stabiliser $\bT_{\eta_I} = \bigcap_{\alpha \in I} \Ker(\alpha) = \rZ(\bL_I)$ is the centre of the standard Levi subgroup $\bL_I$. The \emph{support} of $\xi \in \cA(\bU,2)$ is the set $\{\alpha \in \Delta \mid \xi y_{\alpha} \neq 0\}$, so $\eta_I$ has support $I$. Every element of $\cA(\bU,2)$ with support $I$ is $\bT$-conjugate to $\eta_I$, so $\{\eta_I \mid I \subseteq \Delta\}$ is a complete set of representatives for the $\bB$-orbits on $\cA(\bU,2)$. Of course, $\eta_{\Delta} = \eta$ is regular and represents the dense open orbit for the action of $\bB$ on $\cA(\bU,2)$.
\end{pa}

\begin{rem}\label{rem:T-orbits-reg}
Note that if $x \in \bB$ and $\eta \in \cA(\bU,2)$ then ${}^F({}^x\eta) = {}^{F(x)}({}^F\eta)$. Now, $\bT$ acts transitively on the set $\cA(\bU,2)_{\reg} \subseteq \cA(\bU,2)$ of regular elements so by the Lang--Steinberg theorem $\cA(\bU,2)_{\reg}^F$ is non-empty.
\end{rem}

\begin{pa}\label{pa:gelfand-graev}
If $\eta \in \cA(\bU,2)^F$ is regular then the character $\Gamma_{\eta}^G := \Ind_U^G(\eta^{\vee})$ is called a \emph{Gelfand--Graev character} of $G$.

Let $\mu_p \leqslant \KK(\psi_0)^{\times}$ be the group of $p$th roots of unity. We denote by $\nu : \cG \to \FF_p^{\times}$ the mod-$p$ cyclotomic character, defined by $\tau(\zeta) = \zeta^{\nu(\tau)}$ for all $\zeta \in \mu_p$. Note that $\nu$ has kernel $\cG_{\psi_0}$ so $\cG/\cG_{\psi_0}$ is cyclic. If $\xi \in \cA(\bU,2)^F$ and $k \in \FF_p$ then $(k\xi)^{\natural} = k\xi^{\natural}$, because the trace is $\FF_p$-linear, so $(k\xi)^{\vee} = (\xi^{\vee})^k$. Moreover, ${}^t(\xi^{\vee}) = ({}^t\xi)^{\vee}$ for all $t \in T$. Hence
\begin{equation*}
    \tau(\xi^{\vee}) = (\nu(\tau)\xi)^{\vee}
\end{equation*}
for any $\tau \in \cG$. Recall from \cref{eq:iso-abelianisation} that $\xi$ is determined by the maps $\xi y_{\alpha}$, with $\alpha \in \Delta$, and that $({}^t\xi)y_{\alpha} = \alpha(t)(\xi y_{\alpha})$ for all $t \in \bT$. Thus, if $\xi$ has support $I$ and $k \in \FF_p^{\times}$ then ${}^t\xi = k\xi$ if and only if $\alpha(t) = k$ for all $\alpha \in I$.

If $\xi \in \cA(\bU,2)^F$ then $\xi^{\vee} \in \Irr{U}$ extends to its stabiliser $B_{\xi} = U\rtimes T_{\xi}$. We will write the extensions as $\xi^{\vee}\cdot\theta$, with $\theta \in \Irr{T_{\xi}}$, by which we mean the function defined by $(\xi^{\vee}\cdot \theta)(ut) = \xi^{\vee}(u)\theta(t)$ for all $u \in U$ and $t \in T_{\xi}$. As $T_{\xi} \cong B_{\xi}/U$ is abelian we see that
\begin{equation*}
    \Ind_U^{B_{\xi}}(\xi^{\vee}) 
    = 
    \sum_{\theta \in \Irr{T_{\xi}}} \xi^{\vee}\cdot\theta.
\end{equation*}
\end{pa}

\section{Automorphisms}\label{sec:automorphisms}
\begin{pa}\label{pa:asogenies}
As in \cite{schaeffer-fry-taylor:2023:galois-automorphisms} we define an 
\emph{asogeny} of $\bG$ to be a bijective morphism $\phi : \bG \to \bG$ of algebraic groups. The asogenies form a monoid $\Aso(\bG)$ under composition, which contains the group $\Inn(\bG)$ of inner automorphisms $c_g : x \mapsto gxg^{-1}$, with $g \in \bG$. We denote by $A := \Aso(\bG,\bB,\bT)$ the submonoid of asogenies $\phi$ satisfying $\phi(\bB) = \bB$ and $\phi(\bT) = \bT$. Any $\phi \in A$ determines an automorphism of $W$ which we again denote by $\phi$.

Any $\phi \in A$ determines a bijection $\tau_{\phi} : \Phi \to \Phi$, preserving $\Phi^+$ and $\Delta$, and a function $q_{\phi} : \Phi \to \NN$ such that $\tau_{\phi}(\alpha)\phi = q_{\phi}(\alpha)\alpha$ for all $\alpha \in \Phi$, see \cite[3.2, 3.6]{taylor:2019:the-structure-of-root-data}. Note that each $q_{\phi}(\alpha)$ is a power of $p$. Moreover, 
\begin{itemize}
    \item if $\beta = \tau_{\phi}(\alpha)$ then $\phi\wc\alpha = q_{\phi}(\alpha)\wc\beta$,
    \item and if $\alpha \in \Delta$ there exists $d_{\alpha} \in \GG_m$ such that $\phi(y_{\alpha}(c)) = y_{\beta}(d_{\alpha}c^{q_{\phi}(\alpha)})$ for all $c \in \GG_a$.
\end{itemize}
For $\phi,\psi \in A$ we have $\tau_{\phi\psi} = \tau_{\phi}\tau_{\psi}$ and $q_{\phi\psi}(\alpha) = q_{\phi}(\tau_{\psi}(\alpha))q_{\psi}(\alpha)$.
\end{pa}

\begin{pa}\label{pa:A-action}
If $\phi \in A$ and $\eta \in \cA(\bU,2)$ then we define ${}^{\phi}\eta \in \cA(\bU,2)$ by
\begin{equation*}
({}^{\phi}\eta)(v) = \sum_{\alpha \in \Delta} F_{q_{\phi}(\alpha)}(\eta(\phi^{-1}(v_{\tau_{\phi}(\alpha)})))
\end{equation*}
for all $v \in \Ab(\bU)$. As $\rho = \tau_F$, this agrees with \cref{pa:F-action} when $\phi = F$. By the formula for $q_{\phi\psi}$ in \cref{pa:asogenies} we have ${}^{\phi\psi}\eta = {}^{\phi}({}^{\psi}\eta)$, so this defines an action of the monoid $A$ on $\cA(\bU,2)$.

For $t \in \bT$ we have ${}^{c_t}\eta = {}^t\eta$, where ${}^x\eta$ is as in \cref{sec:unipotent}. As $\phi(\bB_{\eta}) = \bB_{{}^{\phi}\eta}$ it follows from \cref{prop:reg-homs} that $\eta$ is regular if and only if ${}^{\phi}\eta$ is regular. For $\eta \in \cA(\bU,2)$ we let
\begin{equation*}
\Pin_{\eta} = \{\phi \in A \mid {}^{\phi}\eta = \eta\}
\end{equation*}
be the stabiliser of $\eta$ in $A$, which is a submonoid of $A$.

Each $\eta \in \cA(\bU,2)_{\reg}$ determines a unique pinning $\{y_{\alpha}'\}_{\alpha \in \Delta}$ of $(\bG,\bB,\bT)$ satisfying $\eta(y_{\alpha}'(c)) = c$ for all $c \in \GG_a$. This is a bijection between $\cA(\bU,2)_{\reg}$ and the set of pinnings which is compatible with the natural actions of $A$. Hence, $\Pin_{\eta}$ is the stabiliser of the corresponding pinning.
\end{pa}

\begin{prop}\label{prop:Aso-semidirect}
If $\eta \in \cA(\bU,2)$ is regular then $\Aso(\bG) = \Inn(\bG)\rtimes\Pin_{\eta}$ and $A = c_{\bT}\Pin_{\eta}$.
\end{prop}

\begin{proof}
If $\phi \in \Aso(\bG)$ then there exists an $h \in \bG$ such that $({}^h\phi(\bB),{}^h\phi(\bT)) = (\bB,\bT)$ by \cite[Exmp.~4.3.3]{geck:2003:book}, so $c_h\phi \in A$. By \cref{pa:A-action} the element ${}^{c_h\phi}\eta$ is regular so $c_tc_h\phi \in A_{\eta}$ for some $t \in \bT$ by \cref{pa:B-orbits}. In particular, $\phi \in \Inn(\bG)A_{\eta}$, and if $\phi \in A$ then we may take $h = 1$, so $\phi \in c_{\bT}A_{\eta}$. Moreover, if $g \in \bG$ and $\gamma \in A_{\eta}$ satisfy $c_g\gamma \in A_{\eta}$ then $c_g$ normalises $\bB$ and $\bT$, so $g \in \rN_{\bG}(\bB)\cap\rN_{\bG}(\bT) = \bT$. Hence ${}^g\eta = {}^g({}^{\gamma}\eta) = {}^{c_g\gamma}\eta = \eta$, so $g \in \bT_{\eta} = \rZ(\bG)$ and $c_g = \mathrm{id}$.
\end{proof}

\begin{pa}\label{pa:Aso-F}
Suppose now that $\eta \in \cA(\bU,2)_{\reg}^F$, which means that $F \in A_{\eta}$. Then we have $\rC_{\Aso(\bG)}(F) = \rC_{\Inn(\bG)}(F)\rtimes\rC_{A_{\eta}}(F)$ where 
\begin{equation*}
\rC_{\Inn(\bG)}(F) = \{c_g \mid g \in \bG\text{ and }g^{-1}F(g) \in \rZ(\bG)\} \cong (\bG/\rZ(\bG))^F.
\end{equation*}
We have a monoid homomorphism $\rC_{\Aso(\bG)}(F) \to \Aut(G)$ given by restriction. The image of $\rC_{\Inn(\bG)}(F)$ is the subgroup of inner-diagonal automorphisms. The image of $\rC_{A_{\eta}}(F)$ stabilises $U$ and $T$, and a calculation using \cref{prop:lin-chars-geo-lift} shows that it also stabilises $\eta^{\vee}$.
\end{pa}

\begin{pa}\label{pa:regular-embedding}
Let $X = X(\bT)$. By \cite[Lem.~6.5]{taylor:2019:the-structure-of-root-data} there is a smooth regular embedding $\iota : \bG \to \wt{\bG}$, through which we identify $\bG$ with a closed subgroup of $\wt{\bG}$, and a maximal torus $\wt{\bT} \geqslant \bT$ of $\wt{\bG}$ such that
\begin{equation*}
X(\wt{\bT}) = X\oplus_{X/Q}X = \{(\chi,\chi') \in X \oplus X \mid \chi-\chi' \in Q\},
\end{equation*}
the roots of $\wt{\bG}$ are $\{(\alpha,0) \mid \alpha \in \Phi\}$, and the restriction map $\iota^* : X(\wt{\bT}) \to X$ is the projection onto the first factor. In particular, $X(\wt{\bT})/(Q\oplus 0) \cong X$ via $(\chi,\chi') \mapsto \chi'$, so $\rZ(\wt{\bG})$ is smooth and connected.

As $\wt{\bG} = \bG\rZ(\wt{\bG})$ we have $\wt{\bT} = \bT\rZ(\wt{\bG})$, and $\wt{\bB} = \bB\rZ(\wt{\bG})$ is a Borel subgroup of $\wt{\bG}$ with unipotent radical $\bU$. Hence the maps $y_{\alpha}$ and the space $\cA(\bU,2)$ are the same for $\wt{\bG}$ as for $\bG$, so for any $\eta \in \cA(\bU,2)_{\reg}$ we have a monoid $\wt{\Pin}_{\eta} \subseteq \wt{A} := \Aso(\wt{\bG},\wt{\bB},\wt{\bT})$ defined exactly as $\Pin_{\eta}$. We will need the following lifting result to prove (ii) of \cref{thm:A} when $\rZ(\bG)$ is disconnected.
\end{pa}

\begin{prop}\label{prop:lift-asogenies}
Assume $\eta \in \cA(\bU,2)_{\reg}$.
\begin{enumerate}
    \item For each $\gamma \in \Pin_{\eta}$ there is a unique $\tilde\gamma \in \wt{\Pin}_{\eta}$ such that $\tilde\gamma^* = (\gamma^*\oplus\gamma^*)|_{X(\wt{\bT})}$.
    \item The map $A_{\eta} \to \wt{A}_{\eta}$, given by $\gamma \mapsto \tilde\gamma$, is a homomorphism of monoids satisfying $\tilde\gamma|_{\bG} = \gamma$.
\end{enumerate}
\end{prop}

\begin{proof}
(i). As $\gamma^*(Q) \subseteq Q$ the map $f = (\gamma^*\oplus\gamma^*)|_{X(\wt{\bT})}$ is an endomorphism of $X(\wt{\bT})$, and it satisfies $f(\tau_{\gamma}(\alpha),0) = q_{\gamma}(\alpha)(\alpha,0)$ for all $\alpha \in \Delta$, so it is a $p$-morphism of based root data with the same $\tau$ and $q$ as $\gamma^*$. By \cite[Prop.~3.13]{taylor:2019:the-structure-of-root-data}, applied to the pinning $(y_{\alpha}')_{\alpha \in \Delta}$ of $(\wt{\bG},\wt{\bB},\wt{\bT})$ determined by $\eta$ as in \cref{pa:A-action}, there is a unique isotypy $\tilde\gamma$ of pinned groups with $\tilde\gamma^* = f$. As the elements of $\wt{\Pin}_{\eta}$ are exactly the bijective isotypies of pinned groups, by \cref{pa:A-action}, it suffices to show $\tilde\gamma$ is bijective.

The kernel of the isotypy $\tilde\gamma$ is central, so it is contained in $\rZ(\wt{\bG})$. As $f$ is injective we have $\tilde\gamma(\wt{\bT}) = \wt{\bT}$, and the image of $\tilde\gamma$ contains the derived subgroup, so $\tilde\gamma$ is surjective and $\tilde\gamma(\rZ(\wt{\bG})) \leqslant \rZ(\wt{\bG})$. Now $f$ induces $\gamma^*$ on $X(\rZ(\wt{\bG})) = X(\wt{\bT})/(Q\oplus 0) \cong X$, see \cref{pa:regular-embedding}, so under the corresponding identification $\rZ(\wt{\bG}) \cong \bT$ the restriction of $\tilde\gamma$ to $\rZ(\wt{\bG})$ is $\gamma|_{\bT}$, which is injective. Hence $\tilde\gamma$ is injective, so bijective because $\wt{\bG}$ is connected.

(ii). The pinning of $\wt{\bG}$ is the image of that of $\bG$ under $\iota$, so $\tilde\gamma\iota$ and $\iota\gamma$ are isotypies of pinned groups, and 
\begin{equation*}
(\tilde\gamma\iota)^* = \iota^*f = \gamma^*\iota^* = (\iota\gamma)^*.
\end{equation*}
Hence, $\tilde\gamma\iota = \iota\gamma$ by the uniqueness in \cite[Prop.~3.13]{taylor:2019:the-structure-of-root-data}. The same uniqueness shows that $\gamma \mapsto \tilde\gamma$ is a homomorphism.
\end{proof}

\section{Multiplicative Invariants}
\begin{pa}
In this section $\kk$ is a commutative unital ring. We denote by $\kk[M] = \bigoplus_{x \in M} \kk e^x$ the group algebra of $M$ over $\kk$, as in \cite[VI, \S3.1]{bourbaki:2002:lie-groups-ch-4-6}. Recall that $W$ acts naturally on $X := X(\bT)$ and $Y := Y(\bT)$ and these actions are dual in the sense that $\iprod{{}^w\chi}{{}^w\gamma} = \iprod{\chi}{\gamma}$ for all $\chi \in X$ and $\gamma \in Y$.

There is a $\kk$-linear action of $W$ on $\kk[Y]$ defined by setting $we^{\gamma} = e^{{}^w\gamma}$ for all $w \in W$ and $\gamma \in Y$. We denote by $\kk[Y]^W = \bigoplus_{W\gamma \in Y/W} \kk \sigma^{\gamma}$ the algebra of $W$-invariants, where $Y/W$ is the set of $W$-orbits on $Y$ and $\sigma^{\gamma} = \sum_{\gamma' \in W\gamma} e^{\gamma'}$ is the orbit sum. Following \cite{bourbaki:2002:lie-groups-ch-4-6} we will determine the structure of $\kk[Y]^W$.
\end{pa}

\begin{pa}
Let $\cV = \RR\otimes_{\ZZ} Y$ which we consider as a finite dimensional $\RR$-vector space. We identify $Y$ with its canonical image in $\cV$. The action of $W$ on $Y$ extends $\RR$-linearly to an action of $W$ on $\cV$. We equip $\cV$ with a positive-definite symmetric $W$-invariant $\RR$-bilinear form $\dprod{-}{-} : \cV\times \cV \to \RR$. For any $\alpha \in \Phi$ we have
\begin{equation*}
\iprod{\alpha}{-} = 2\dprod{\wc\alpha}{-}/\dprod{\wc\alpha}{\wc\alpha}
\end{equation*}
where we extend $\iprod{-}{-}$ to a function $X \times \cV \to \RR$ by setting $\iprod{\chi}{c\otimes\gamma} = c\iprod{\chi}{\gamma}$ for all $c \in \RR$, $\chi \in X$, and $\gamma \in Y$, and extending $\ZZ$-linearly.

Recall that the set $\wc\Phi \subseteq \cV$ is a crystallographic root system with corresponding reflection group $W$. We have a partial order $\preceq$ on $\cV$ defined by setting $\gamma \preceq \lambda$ if and only if $\lambda - \gamma \in \sum_{\alpha \in \Delta} \NN\wc\alpha$, where $\NN = \{0,1,2,\dots\}$.
\end{pa}

\begin{prop}\label{prop:pos-cone-reps}
The natural map $\cV^+ \to \cV/W$ is a bijection, where
\begin{equation*}
\cV^+ = \{\lambda \in \cV \mid \iprod{\alpha}{\lambda} \geq 0\text{ for all }\alpha
\in \Delta\}.
\end{equation*}
Moreover, if $Y^+ = Y \cap \cV^+$ and $\lambda \in Y^+$ then ${}^w\lambda \preceq \lambda$ for all $w \in W$. In particular, the natural map $Y^+ \to Y/W$ is a bijection and $\lambda$ is the unique maximal element of $W\lambda$ with respect to $\preceq$.
\end{prop}

\begin{proof}
The first statement is shown in \cite[\S1.12]{humphreys:1990:reflection-groups}. The second follows from \cite[VI, \S1, no.~6, Prop.~18]{bourbaki:2002:lie-groups-ch-4-6}, applied to $\wc\Phi$, because $\lambda - {}^w\lambda \in \wc{Q}$.
\end{proof}

\begin{pa}
By \cref{prop:pos-cone-reps}, $\{\sigma^{\gamma} \mid \gamma \in Y^+\}$ is a basis of $\kk[Y]^W$. We say $x \in \kk[Y]$ is a \emph{mountain} if
\begin{equation*}
x \in e^{\lambda} + \sum_{\gamma \prec \lambda} \kk e^{\gamma}
\end{equation*}
for some $\lambda \in Y$, which is called the \emph{peak} of $x$. If $\lambda \in Y^+$ then $\sigma^{\lambda}$ is an example of a mountain, whose peak is $\lambda$ by \cref{prop:pos-cone-reps}.

If $x \in \kk[Y]^W$ is a mountain with peak $\lambda \in Y$ then the support of $x$ is a union of $W$-orbits, each contained in $\{\mu \in Y \mid \mu \preceq \lambda\}$. In particular, ${}^w\lambda \preceq \lambda$ for all $w \in W$, so $\lambda \in Y^+$ by \cref{prop:pos-cone-reps}. As each $W$-orbit meets $Y^+$, we have
\begin{equation*}
x \in \sigma^{\lambda} + \sum_{\substack{\gamma \in Y^+\\ \gamma \prec \lambda}} \kk \sigma^{\gamma}.
\end{equation*}

If $\lambda \in Y^+$ then the set $\{\gamma \in Y^+ \mid \gamma \preceq \lambda\}$ is finite. Indeed, if $\gamma$ is in this set then $\lambda+\gamma \in \cV^+$ and $\lambda-\gamma \in \sum_{\alpha \in \Delta} \NN\wc\alpha$ so
\begin{equation*}
\dprod{\lambda}{\lambda} - \dprod{\gamma}{\gamma} = \dprod{\lambda-\gamma}{\lambda+\gamma} \geq 0,
\end{equation*}
and the lattice $Y$ contains only finitely many elements of bounded length.
The following is a modification of the proof of \cite[VI, \S3.4, Lem.~4]{bourbaki:2002:lie-groups-ch-4-6}.
\end{pa}

\begin{prop}\label{prop:basis-of-invariants}
If $x_{\gamma} \in \kk[Y]^W$ is a mountain with peak $\gamma$ for each $\gamma \in Y^+$, then $\kk[Y]^W = \bigoplus_{\gamma \in Y^+} \kk x_{\gamma}$.
\end{prop}

\begin{proof}
Let $M = \sum_{\gamma \in Y^+} \kk x_{\gamma}$ be the $\kk$-submodule of $\kk[Y]^W$ generated by the $x_{\gamma}$. Suppose for a contradiction that $M \neq \kk[Y]^W$. Then the set $\cS = \{\gamma \in Y^+ \mid \sigma^{\gamma} \not\in M\}$ is non-empty. We choose $\lambda \in \cS$ to be minimal with respect to $\preceq$, which is possible by the finiteness noted above. We now have
\begin{equation*}
x_{\lambda}-\sigma^{\lambda} \in \sum_{\substack{\gamma \in Y^+\\ \gamma \prec \lambda}} \kk \sigma^{\gamma}
\end{equation*}
so by the minimality of $\lambda$ we must have $x_{\lambda} - \sigma^{\lambda} \in M$ so $\sigma^{\lambda} \in M$, a contradiction.

Now suppose $a = \sum_{\gamma \in Y^+} a_{\gamma}x_{\gamma} \in \kk[Y]^W$ where $a_{\gamma} \in \kk$ and $\cT = \{\gamma \in Y^+ \mid a_{\gamma} \neq 0\}$ is a finite non-empty set. We write $a = \sum_{\mu \in Y} b_{\mu}e^{\mu}$ with $b_{\mu} \in \kk$. Being finite $\cT$ contains a maximal element, say $\lambda \in \cT$. As each $x_{\gamma}$ is a mountain we must have $b_{\lambda} = a_{\lambda} \neq 0$ so $a \neq 0$. Therefore $M$ is a direct sum.
\end{proof}

\begin{pa}\label{pa:Q-perp}
It is shown in \cite[VI, \S3.4, Thm.~1]{bourbaki:2002:lie-groups-ch-4-6} that $\kk[\wc\Lambda]^W$ is a polynomial algebra, where $\wc\Lambda$ is the coweight lattice. Let $Q^{\perp} = \{\gamma \in Y \mid \iprod{\chi}{\gamma} = 0$ for all $\chi \in Q\}$ be the annihilator of the root lattice. As $W$ is generated by the reflections $\gamma \mapsto \gamma - \iprod{\alpha}{\gamma}\wc\alpha$ we have $Q^{\perp} = Y^W$, so $\kk[Q^{\perp}] \subseteq \kk[Y]^W$ is a $\kk$-subalgebra because $e^{\gamma} = \sigma^{\gamma}$ for any $\gamma \in Q^{\perp}$. We wish to show that $\kk[Y]^W$ is a polynomial algebra over $\kk[Q^{\perp}]$ and to write down explicit generators.

This holds when $X/Q$ is torsion free. Over $\CC$ this is due to Farkas \cite[Thm.~7]{farkas:1986:mult-invariants}. We give the short argument, which works over any $\kk$. For the universal groups of \cite{Maslowski} a basis of $Y$ as in the following theorem is constructed case by case in \cite[Def.~6.10, Prop.~6.11, Prop.~7.5]{Maslowski}.
\end{pa}

\begin{thm}\label{thm:invariants}
Assume $X/Q$ is torsion free and let $\Delta = \{\alpha_1,\dots,\alpha_r\}$ be an enumeration of the simple roots. There exists a basis $\{\gamma_1,\dots,\gamma_n\}$ of $Y$ such that $\iprod{\alpha_i}{\gamma_j} = \delta_{ij}$ for all $i \in \{1,\dots,r\}$ and $j \in \{1,\dots,n\}$.  Furthermore, for any such basis we have an isomorphism
\begin{equation*}
\kk[Q^{\perp}]\otimes_{\kk} \kk[X_1,\dots,X_r] \to \kk[Y]^W
\end{equation*}
of $\kk$-algebras sending $e^{\xi}\otimes 1$ to $e^{\xi}$ and $1\otimes X_i$ to $\sigma^{\gamma_i}$.
\end{thm}

\begin{proof}
As $X/Q$ is torsion free we may find a basis $\{\chi_1,\dots,\chi_n\}$ of $X$ such that $\Delta = \{\chi_1,\dots,\chi_r\}$. Now we simply take $\{\gamma_1,\dots,\gamma_n\}$ to be the basis of $Y$ satisfying $\iprod{\chi_i}{\gamma_j} = \delta_{ij}$ for all $i,j \in \{1,\dots,n\}$. Note that $\{\gamma_{r+1},\dots,\gamma_n\}$ is a basis of $Q^{\perp}$.

Let $\phi : \kk[X_1,\dots,X_r] \to \kk[Y]^W$ be the homomorphism of $\kk$-algebras satisfying $\phi(X_i) = \sigma^{\gamma_i}$. If $\gamma \in Y^+$ then we may write $\gamma = a_1\gamma_1+\cdots+a_r\gamma_r + \xi$, with $a_i \geq 0$ and $\xi \in Q^{\perp}$. We claim that $x_{\gamma} = \phi(X_1^{a_1}\cdots X_r^{a_r})e^{\xi}$ is a mountain with peak $\gamma$. If $x,y \in \kk[Y]$ are mountains with peaks $\lambda,\mu$ then $xy$ is a mountain with peak $\lambda+\mu$. Indeed, every term of $xy$ is a multiple of some $e^{\nu+\nu'}$ with $\nu \preceq \lambda$ and $\nu' \preceq \mu$, and 
\begin{equation*}
(\lambda+\mu)-(\nu+\nu') = (\lambda-\nu)+(\mu-\nu')
\end{equation*}
is zero only if $\nu = \lambda$ and $\nu' = \mu$, because the simple coroots are linearly independent. The claim follows because $\sigma^{\gamma_i}$ and $e^{\xi}$ are mountains with peaks $\gamma_i$ and $\xi$. We now apply \cref{prop:basis-of-invariants}.
\end{proof}

\section{The Dual of a Torus}\label{sec:dual-torus}
\begin{pa}
If $M$ is a $\ZZ$-module then we denote by $M_{(p)} \cong \ZZ_{(p)} \otimes_{\ZZ} M$ the localisation of $M$ at the prime ideal $(p)$, see \cite[Chp.~3]{atiyah-macdonald:1969:comm-algebra}, whose elements we write $x/r$ with $x \in M$ and $r \in \ZZ - (p)$. If $M$ is torsion free then the natural map $M \to M_{(p)}$ is injective. If $\pi : M \to N$ is a $\ZZ$-module homomorphism then we will denote again by $\pi$ the homomorphism $M_{(p)} \to N_{(p)}$ defined by $\pi(x/r) = \pi(x)/r$ for all $x \in M$ and $r \in \ZZ - (p)$. We fix once and for all a surjective homomorphism $\imath : \ZZ_{(p)} \to \FF^{\times}$ with kernel $\ZZ$.
\end{pa}

\begin{pa}\label{pa:dual-torus}
Assume $\bS$ is a torus with character and cocharacter groups $X = X(\bS)$ and $Y = Y(\bS)$ respectively. The canonical perfect pairing $\iprod{-}{-} : X \times Y \to \ZZ$ extends to a perfect pairing $X_{(p)} \times Y_{(p)} \to \ZZ_{(p)}$ by setting $\iprod{x/r}{\gamma/s} = \iprod{x}{\gamma}/rs$ for all $x \in X$, $\gamma \in Y$, and $r,s \in \ZZ - (p)$.

We define the torus \emph{dual} to $\bS$ to be $\bS^{\star} := X_{(p)}/X$ with the product taken multiplicatively, i.e., $(\lambda+X)(\lambda'+X) = (\lambda+\lambda')+X$ for any $\lambda,\lambda' \in X_{(p)}$. As $X$ is free and $\imath$ induces an isomorphism $\ZZ_{(p)}/\ZZ \to \FF^{\times}$, we have $\bS^{\star} \cong X\otimes_{\ZZ}(\ZZ_{(p)}/\ZZ) \cong X\otimes_{\ZZ}\FF^{\times}$. 

By \cite[Ex.~1.2.5, Prop.~1.2.10]{digne-michel:2020:book} this is the group of points of the torus with coordinate ring $\FF[Y]$, whose cocharacter group is $X$. Transporting the structure, $\bS^{\star}$ is a torus dual to $\bS$ in the sense of \cite[Def.~11.1.10]{digne-michel:2020:book}. Each $\gamma \in Y$ defines a character $e^{\gamma}$ of $\bS^{\star}$ by
\begin{equation*}
e^{\gamma}(\lambda+X) = \imath(\iprod{\lambda}{\gamma})
\end{equation*}
for all $\lambda \in X_{(p)}$.
\end{pa}

\begin{pa}\label{pa:dual-morphism}
If $\phi : \bS_1 \to \bS_2$ is a morphism of algebraic groups between two tori then we denote by $\phi^* : X(\bS_2) \to X(\bS_1)$ and $\phi_* : Y(\bS_1) \to Y(\bS_2)$ the $\ZZ$-module homomorphisms defined by $\phi^*(x) = x\phi$ and $\phi_*(\gamma) = \phi\gamma$. The homomorphism $\phi^*$ induces a homomorphism $\phi^{\star} : \bS_2^{\star} \to \bS_1^{\star}$ defined by
\begin{equation*}
\phi^{\star}(\lambda+X(\bS_2)) = \phi^*(\lambda)+X(\bS_1).
\end{equation*}
As $\iprod{\phi^*(\lambda)}{\gamma} = \iprod{\lambda}{\phi_*(\gamma)}$, we have $e^{\gamma}\circ\phi^{\star} = e^{\phi_*(\gamma)}$ for all $\gamma \in Y(\bS_1)$, so $\phi^{\star}$ is the morphism of tori whose comorphism $\FF[Y(\bS_1)] \to \FF[Y(\bS_2)]$ is induced by $\phi_*$, i.e., the dual morphism of $\phi$.  If $F$ is a Frobenius root of $\bS$ then $(\bS^{\star},F^{\star})$ is dual to $(\bS,F)$ in the sense of \cite[Def.~11.1.12]{digne-michel:2020:book}.

\end{pa}

\begin{pa}\label{pa:kappa}
The field $\KK^{\ab}$ contains all roots of unity. We fix once and for all an isomorphism $\kappa : \FF^{\times} \to \mu_{p'}$, where $\mu_{p'} \leqslant (\KK^{\ab})^{\times}$ is the group of roots of unity of order prime to $p$. If $H$ is a finite abelian group of order prime to $p$ then $\theta \mapsto \kappa\circ\theta$ is an isomorphism $X(H) := \Hom(H,\FF^{\times}) \to \Irr{H}$.

Now assume $\bS$ is a torus, with $X = X(\bS)$, and $F : \bS \to \bS$ is a Frobenius root, so $\abs{\bS^F}$ is prime to $p$. As $\bS$ is commutative, the Lang map $\Lang : \bS \to \bS$, defined by $\Lang(t) = t^{-1}F(t)$, is a homomorphism with kernel $\bS^F$, and writing $X$ additively we have $\Lang^* = F^* - 1$ on $X$, hence also on $X_{(p)}$. In particular, $\lambda+X \in \bS^{\star}$ is $F^{\star}$-fixed if and only if $\Lang^*(\lambda) \in X$.
\end{pa}

The following is well known, see \cite[Prop.~11.1.7(i)]{digne-michel:2020:book} and \cite[Prop.~11.1.14]{digne-michel:2020:book}.

\begin{lem}\label{lem:char-tori-param}
Assume $\bS$ is a torus and $F : \bS \to \bS$ is a Frobenius root.
\begin{enumerate}
    \item We have a group isomorphism $(\bS^{\star})^{F^{\star}} \to \Irr{\bS^F}$, denoted $s \mapsto \hat{s}$, defined by $\lambda+X \mapsto \kappa\circ\Res_{\bS^F}^{\bS}(\Lang^*(\lambda))$.
    \item If $\phi : \bS \to \bS'$ is a morphism to a torus $\bS'$ with Frobenius root $F'$ such that $\phi F = F'\phi$, then $\phi^{\star}$ maps $(\bS'^{\star})^{F'^{\star}}$ into $(\bS^{\star})^{F^{\star}}$ and $\widehat{\phi^{\star}(s)} = \hat{s}\circ\phi|_{\bS^F}$ for all $s \in (\bS'^{\star})^{F'^{\star}}$.
\end{enumerate}
\end{lem}

\begin{proof}
(i). By \cite[Prop.~11.1.7(i)]{digne-michel:2020:book} restriction gives an isomorphism $X/\Lang^*(X) \to X(\bS^F)$, and $\Lang^*$ is invertible on $X_{(p)}$ because $\abs{\bS^F}$ is prime to $p$, so $\lambda+X \mapsto \Lang^*(\lambda)+\Lang^*(X)$ is an isomorphism $(\bS^{\star})^{F^{\star}} \to X/\Lang^*(X)$. (ii). Apply $X(-)$ to $\phi F = F'\phi$ and $\phi\circ\Lang = \Lang'\circ\phi$.
\end{proof}

\begin{pa}\label{pa:tori-dual-bij}
We now consider our maximal torus $\bT$ of $\bG$. The action of $W$ on $X = X(\bT)$ extends linearly to an action of $W$ on $X_{(p)}$ and thus to an action of $W$ on $\bT^{\star}$, which we denote by $(w,s) \mapsto {}^ws$ for any $w \in W$ and $s \in \bT^{\star}$. If $w \in W$ then we have a Frobenius root $wF : \bT \to \bT$, defined by $t \mapsto {}^wF(t)$, and bijections
\begin{equation*}
\begin{tikzcd}
  (\bT^{\star})^{w^{-1}F^{\star}}
    \ar[r]
& 
  (\bT^{\star})^{F^{\star}w^{-1}}
    \ar[r]
& 
  \Irr{\bT^{wF}}.
\end{tikzcd}
\end{equation*}
The first map is given by $s \mapsto {}^ws$ and the second is given by \cref{lem:char-tori-param} because $(wF)^{\star} = F^{\star}w^{-1}$ is the Frobenius root $s \mapsto F^{\star}({}^{w^{-1}}s)$. Explicitly, if $s = \lambda+X \in (\bT^{\star})^{w^{-1}F^{\star}}$, with $\lambda \in X_{(p)}$, then $F^*\lambda - {}^w\lambda \in X$ and the image of $s$ is
\begin{equation*}
\hat{s}_w = \kappa\circ\Res_{\bT^{wF}}^{\bT}(F^*\lambda - {}^w\lambda) \in \Irr{\bT^{wF}}.
\end{equation*}
This bijection is the one defined by Lusztig in \cite[\S8.4]{lusztig:1984:characters-of-reductive-groups}, see also \cite[Lem.~2.5.7]{geck-malle:2020:the-character-theory-of-finite-groups-of-lie-type}, that we will use below.
\end{pa}

\section{A Combinatorial Bijection}
\begin{pa}
In this section we assume that $\rZ(\bG)$ is smooth and connected, so that $X/Q$ is torsion free. We fix a basis $\cB$ of $X$ containing $\Delta$ and we let $\cB^* = \{\chi^* \mid \chi \in \cB\}$ be the dual basis so that $\iprod{\chi}{\psi^*}$ is $1$ if $\chi = \psi$ and $0$ otherwise.

We consider the $\FF$-vector space $\bV = \FF\otimes_{\ZZ} X$ and, abusing notation, we write $\chi$ for the image $1\otimes\chi \in \bV$ of $\chi \in X$. In this way $\cB$ is a basis of $\bV$. We extend $\iprod{-}{-}$ to a function $\bV \times Y \to \FF$ by setting $\iprod{a\chi}{\gamma} = a\iprod{\chi}{\gamma}$ for all $a \in \FF$, $\chi \in X$, and $\gamma \in Y$. In particular, every vector $v \in \bV$ has a unique decomposition $v = \sum_{\chi \in \cB} \iprod{v}{\chi^*}\chi$. The set
\begin{equation*}
\bO = \{v \in \bV \mid \iprod{v}{\chi^*} \neq 0\text{ for all }\chi \in \cB\setminus\Delta\}
\end{equation*}
is an open subset of $\bV$, considered as an affine variety.
\end{pa}

\begin{prop}\label{prop:W-orbits-bij}
We have a bijection $\bT^{\star}/W \to \bO$ defined by setting
\begin{equation*}
[s] \mapsto \sum_{\chi \in \cB} \sigma^{\chi^*}(s)\chi.
\end{equation*}
\end{prop}

\begin{proof}
By \cite[II, Prop.~6.15]{borel:1991:linear-algebraic-groups}, see also
\cite[AG, Thm.~3.8]{borel:1991:linear-algebraic-groups}, we have a bijection
\begin{equation*}
\bT^{\star}/W \to \Hom_{\FF\mathrm{-alg}}(\FF[Y]^W,\FF)
\end{equation*}
given by $[s] \mapsto \varepsilon_s$, where $\varepsilon_s$ is the evaluation map. The statement is now a consequence of \cref{thm:invariants}.
\end{proof}

\begin{pa}
Recall that if $I \subseteq \Delta$ is a subset of the simple roots then $\bT \leqslant \bL_I \leqslant \bG$ is the corresponding standard Levi subgroup. If $\bZ_I := \rZ(\bL_I) \leqslant \bT$ is its centre then we denote by $\pi_I : X \twoheadrightarrow X(\bZ_I)$ the canonical restriction map. The kernel of this homomorphism is the $\ZZ$-submodule $Q_I \subseteq X$ generated by $I$. As $X/Q$ is torsion free and $Q_I$ is a summand of $Q$, the quotient $X/Q_I$ is also torsion free, so $\bZ_I$ is smooth and connected.

We define
\begin{equation*}
\bX^{\star} := \bigsqcup_{I \subseteq \Delta} \bZ_I^{\star}
\end{equation*}
to be the disjoint union of the dual tori. If $I \subseteq \Delta$ is a subset then we denote by $\bO_I \subseteq \bO$ the subset of vectors $v \in \bO$ satisfying $I = \{\chi \in \cB \mid \iprod{v}{\chi^*} = 0\}$. Clearly $\bO = \bigsqcup_{I \subseteq \Delta} \bO_I$. As $\cB\setminus I$ generates a complement in $X$ to $Q_I$ we see that we have a bijection $\tilde\pi_I : \bO_I \to \bZ_I^{\star}$ given by
\begin{equation*}
\tilde\pi_I \left(\sum_{\chi \in \cB\setminus I} a_{\chi}\chi\right) = \sum_{\chi \in \cB\setminus I} \pi_I(\chi) \otimes a_{\chi},
\end{equation*}
where here we make the identification $\bZ_I^{\star} \cong X(\bZ_I) \otimes_{\ZZ} \FF^{\times}$ of \cref{pa:dual-torus}. Hence sending $v \in \bO_I$ to $(I,\tilde\pi_I(v))$ defines a bijection $\bO \to \bX^{\star}$, and composing with \cref{prop:W-orbits-bij} we obtain a bijection
\begin{equation*}
\Theta : \bT^{\star}/W \to \bX^{\star}.
\end{equation*}
\end{pa}

\begin{pa}
Recall the notation $\tau_{\phi}$, $q_{\phi}$ from \cref{pa:asogenies}. If $\phi \in \Aso(\bG,\bB,\bT)$ then $\phi(\bZ_I) = \bZ_{\tau_{\phi}(I)}$ so we obtain a dual morphism $\phi^{\star} : \bZ_{\tau_{\phi}(I)}^{\star} \to \bZ_I^{\star}$. In particular, we get a morphism $\phi^{\star} : \bX^{\star} \to \bX^{\star}$ defined by setting
\begin{equation*}
\phi^{\star}(\tau_{\phi}(I),z) = (I,\phi^{\star}(z)).
\end{equation*}
Taking $I = \emptyset$ we get $\phi^{\star} : \bT^{\star} \to \bT^{\star}$. As $\phi$ stabilises $\rN_{\bG}(\bT)$ it induces an automorphism $w \mapsto \phi(w)$ of $W$, and $\phi^{\star}\circ\phi(w) = w\circ\phi^{\star}$, so $\phi^{\star}$ induces a map $\bT^{\star}/W \to \bT^{\star}/W$.
\end{pa}

\begin{prop}\label{prop:Theta-Aso}
If $\phi \in \Aso(\bG,\bB,\bT)$ then $\Theta(\phi^{\star}([s])) = \phi^{\star}(\Theta([s]))$ for any $[s] \in \bT^{\star}/W$.
\end{prop}

\begin{proof}
By \cref{pa:dual-morphism} we have $e^{\gamma}(\phi^{\star}(s)) = e^{\phi\gamma}(s)$ for any $s \in \bT^{\star}$ and $\gamma \in Y$. If $\gamma \in Y$ then the map $W\gamma \to W\phi\gamma$, given by $\gamma' \mapsto \phi\gamma'$, is surjective, because $\phi(w\gamma) = \phi(w)\phi\gamma$, and it is injective because $\phi_*$ is injective. It follows that
\begin{equation*}
\sigma^{\gamma}(\phi^{\star}(s)) = \sum_{\gamma' \in W\gamma} e^{\phi\gamma'}(s) = \sigma^{\phi\gamma}(s).
\end{equation*}

Setting $\tau = \tau_{\phi}$ we have for any $\alpha,\beta \in \Delta$ that
\begin{equation*}
q_{\phi}(\alpha)\delta_{\alpha\beta} = \iprod{q_{\phi}(\alpha)\alpha}{\beta^*} = \iprod{\tau(\alpha)\phi}{\beta^*} = \iprod{\tau(\alpha)}{\phi\beta^*}.
\end{equation*}
As $\{\chi^* \mid \chi \in \cB\setminus\Delta\}$ is a basis of $Q^{\perp}$ this implies that $\phi\beta^* = q_{\phi}(\beta)\tau(\beta)^* + \xi_{\beta}$ for some $\xi_{\beta} \in Q^{\perp}$. As $W$ fixes $Q^{\perp}$ by \cref{pa:Q-perp} and $q_{\phi}(\alpha)$ is a power of $p$ by \cref{pa:asogenies}, we get
\begin{equation*}
\sigma^{\alpha^*}(\phi^{\star}(s)) = \sigma^{\phi\alpha^*}(s) = e^{\xi_{\alpha}}(s)\sigma^{\tau(\alpha)^*}(s)^{q_{\phi}(\alpha)}
\end{equation*}
for any $\alpha \in \Delta$. So if $I = \{\chi \in \cB \mid \sigma^{\chi^*}(s) = 0\} \subseteq \Delta$ then $I = \tau(J)$ where $J = \{\chi \in \cB \mid \sigma^{\chi^*}(\phi^{\star}(s)) = 0\}$.

As $Q^{\perp}$ is $\phi_*$-stable and $\sigma^{\gamma} = e^{\gamma}$ for $\gamma \in Q^{\perp}$, it follows that for any $\psi \in \cB\setminus J$ we have
\begin{equation*}
\sigma^{\psi^*}(\phi^{\star}(s)) = \prod_{\chi \in \cB\setminus I} \sigma^{\chi^*}(s)^{\iprod{\chi}{\phi\psi^*}}.
\end{equation*}
Writing $\chi\phi = \sum_{\psi \in \cB}\iprod{\chi}{\phi\psi^*}\psi$ we therefore get
\begin{equation*}
\phi^{\star}(\Theta([s]))
= \sum_{\chi \in \cB\setminus I} \pi_J(\chi\phi) \otimes \sigma^{\chi^*}(s)
= \sum_{\psi \in \cB\setminus J} \pi_J(\psi) \otimes \prod_{\chi \in \cB\setminus I}\sigma^{\chi^*}(s)^{\iprod{\chi}{\phi\psi^*}}
= \Theta(\phi^{\star}([s])),
\end{equation*}
where the first equality holds because $\pi_J(\chi\phi) = \phi^*(\pi_I(\chi))$ for any $\chi \in X$.
\end{proof}

\begin{rem}
The bijection $\Theta$ does not depend on the choice of the basis $\cB$ containing $\Delta$. This follows from the calculation in the proof of \cref{prop:Theta-Aso}, taking $\phi$ to be the identity and using two different bases. However, it does depend on the homomorphism $\imath$ fixed in \cref{sec:dual-torus}.
\end{rem}

\begin{cor}\label{cor:Theta-fixed}
The bijection $\Theta$ restricts to a bijection
\begin{equation*}
(\bT^{\star}/W)^{F^{\star}} \to (\bX^{\star})^{F^{\star}} = \bigsqcup_{\substack{I \subseteq \Delta/\rho}} (\bZ_I^{\star})^{F^{\star}}.
\end{equation*}
\end{cor}

\begin{proof}
As $F \in \Aso(\bG,\bB,\bT)$ the first statement follows from \cref{prop:Theta-Aso}. As $\tau_F = \rho$ we have $F^{\star}(I,z) = (\rho^{-1}(I),F^{\star}(z))$ by definition, so $(I,z)$ is $F^{\star}$-fixed if and only if $I \subseteq \Delta/\rho$ and $F^{\star}(z) = z$. Here, if $I \subseteq \Delta/\rho$ then $\bZ_I$ is $F$-stable and $F^{\star}$ is the dual of the Frobenius root $F|_{\bZ_I}$.
\end{proof}

\begin{pa}
We end with one more consideration. As $\rZ(\bG)$ is smooth and connected, the group $(\bT^{\star})^W$ of $W$-fixed points is identified with the centre of the dual group of $\bG$. It is $F^{\star}$-stable, but need not be connected, and $((\bT^{\star})^W)^{F^{\star}} \leqslant (\bT^{\star})^{w^{-1}F^{\star}}$ for all $w \in W$.

If $I \subseteq \Delta$ then we denote by $\iota_I : \bZ_I \to \bT$ the inclusion. If $z \in (\bT^{\star})^W$ and $(I,z') \in \bX^{\star}$ then we set $(I,z')z := (I,z'\iota_I^{\star}(z))$, which defines an action of $(\bT^{\star})^W$ on $\bX^{\star}$.
\end{pa}

\begin{lem}\label{lem:Theta-linear}
If $z \in (\bT^{\star})^W$ then $\Theta([sz]) = \Theta([s])z$ for any $s \in
\bT^{\star}$.
\end{lem}

\begin{proof}
As $z$ is $W$-invariant, if $\gamma \in Y$ then
\begin{equation*}
\sigma^{\gamma}(sz)
=
\sum_{\gamma' \in W\gamma} e^{\gamma'}(sz)
= 
\sum_{\gamma' \in W\gamma} e^{\gamma'}(s)e^{\gamma'}(z)
=
e^{\gamma}(z)\sigma^{\gamma}(s).
\end{equation*}
In particular, $I = \{\chi \in \cB \mid \sigma^{\chi^*}(s) = 0\}$ is also the set of $\chi \in \cB$ with $\sigma^{\chi^*}(sz) = 0$, so
\begin{equation*}
\Theta([sz])
=
\sum_{\chi \in \cB\setminus I} \pi_I(\chi) \otimes e^{\chi^*}(z)\sigma^{\chi^*}(s)
=
\Theta([s])z.
\end{equation*}
Here we use that $z = \sum_{\chi \in \cB} \chi \otimes e^{\chi^*}(z)$ in $X\otimes_{\ZZ}\FF^{\times}$, so that $\iota_I^{\star}(z) = \sum_{\chi \in \cB\setminus I} \pi_I(\chi) \otimes e^{\chi^*}(z)$.
\end{proof}

\section{Proof of \texorpdfstring{\cref{thm:A}}{Theorem A}}\label{sec:proof-A}
\begin{pa}\label{pa:setup-proof}
Throughout this section $\KK = \QQ_p$, so $\cG = \Gal(\QQ_p^{\ab}/\QQ_p)$. We fix a regular element $\eta \in \cA(\bU,2)_{\reg}^F$ and let $\bG \leqslant \wt{\bG}$ be the regular embedding of \cref{pa:regular-embedding}. As $F \in \Pin_{\eta}$ we have the lift $\wt{F} \in \wt{\Pin}_{\eta}$ of \cref{prop:lift-asogenies}, which is a Frobenius root of $\wt{\bG}$ by the proof of \cite[Lem.~6.5]{taylor:2019:the-structure-of-root-data}. We denote it again by $F$ and set $\wt{G} = \wt{\bG}^F$, $\wt{B} = \wt{\bB}^F$ and $\wt{T} = \wt{\bT}^F$. If $\phi \in \Pin_{\eta}$ commutes with $F$ then so does its lift $\tilde\phi$, by \cref{prop:lift-asogenies}(ii).

As $\wt{\bG} = \bG\wt{\bT}$ and $\bG\cap\wt{\bT} = \bT$ is connected, the Lang--Steinberg theorem gives $\wt{G} = G\wt{T}$ and $\wt{B} = B\wt{T}$, so $\wt{T}/T \cong \wt{B}/B \cong \wt{G}/G$ is an abelian $p'$-group. In particular, $G$ contains every $p$-element of $\wt{G}$, so $\rO^{p'}(\wt{G}) = \rO^{p'}(G)$ and we may consider $\Irr{\wt{G}/G}$ as a subset of $\Irr{\wt{G}/\rO^{p'}(\wt{G})}$. Identifying $\wt{B}/B \cong \wt{G}/G$ we also consider $\Irr{\wt{G}/G}$ as a subset of $\Irr{\wt{B}/B}$.

The centre of $\wt{\bG}$ is smooth and connected, so \cref{sec:dual-torus} and the results of the previous section apply to $\wt{\bG}$, whose simple roots we identify with $\Delta$. We decorate the resulting objects with a tilde, so we have the bijection
\begin{equation*}
\wt\Theta : \wt{\bT}^{\star}/W \to \wt{\bX}^{\star} = \bigsqcup_{I \subseteq \Delta}\wt{\bZ}_I^{\star},
\end{equation*}
where $\wt{\bZ}_I = \rZ(\wt{\bL}_I)$ is the centre of the standard Levi subgroup $\wt{\bL}_I = \bL_I\rZ(\wt{\bG})$. If $I \subseteq \Delta/\rho$ then we set $\wt{Z}_I = \wt{\bZ}_I^F$ and $Z_I = \wt{Z}_I \cap T = \bZ_I^F$. In particular, $\wt{Z}_{\Delta} = \rZ(\wt{G})$ and $Z_{\Delta} = \rZ(G)$.
\end{pa}

\begin{pa}
If $s \in \wt{\bT}^{\star}$ then we denote by $\rT_W(s,F) = \{w \in W \mid F^{\star}(s) = {}^ws\}$ the transporter of $s$ and $F^{\star}(s)$. If $w \in \rT_W(s,F)$ then $s \in (\wt{\bT}^{\star})^{w^{-1}F^{\star}}$ and we have the character $\hat{s}_w \in \Irr{\wt{\bT}^{wF}}$ defined in \cref{pa:tori-dual-bij}. Applying the construction of Deligne--Lusztig to $\hat{s}_w$ we obtain a virtual character $R_w(s) \in \ZZ\Irr{\wt{G}}$.

Given $[s] \in (\wt{\bT}^{\star}/W)^{F^{\star}}$ we define, following \cite[\S10]{deligne-lusztig:1976:representations-of-reductive-groups}, a virtual character
\begin{equation*}
\tilde\chi_{[s]} = \frac{1}{\abs{\rC_W(s)}}\sum_{w \in \rT_W(s,F)} (-1)^{\ell(w)}R_w(s).
\end{equation*}
Note that this does not depend on the choice of $s$ in its $W$-orbit, because if $x \in W$ then $R_{F^{-1}(x)wx^{-1}}({}^xs) = R_w(s)$. The following is \cite[Thm.~10.7]{deligne-lusztig:1976:representations-of-reductive-groups}, see also \cite[Cor.~12.4.10]{digne-michel:2020:book} for the case of Frobenius roots.
\end{pa}

\begin{thm}[Deligne--Lusztig]\label{thm:GG-con-centre}
The map $[s] \mapsto \tilde\chi_{[s]}$ is a bijection $(\wt{\bT}^{\star}/W)^{F^{\star}} \to \Irr[\reg]{\wt{G}}$ and $\Gamma_{\xi}^{\wt{G}} = \sum_{[s]} \tilde\chi_{[s]}$ for any regular $\xi \in \cA(\bU,2)^F$.
\end{thm}

\begin{lem}\label{lem:dual-reg-degree}
If $[s] \in (\wt{\bT}^{\star}/W)^{F^{\star}}$ then $D_{\wt{\bG}}(\tilde\chi_{[s]})$ takes the value $1$ on every regular unipotent element of $\wt{G}$. In particular, $D_{\wt{\bG}}(\tilde\chi_{[s]})(1) \equiv 1 \pmod{p}$.
\end{lem}

\begin{proof}
We have 
\begin{equation*}
D_{\wt{\bG}}(\tilde\chi_{[s]}) = \abs{\rC_W(s)}^{-1}\sum_{w \in \rT_W(s,F)} R_w(s)
\end{equation*}
because $D_{\wt{\bG}}(R_w(s)) = (-1)^{\ell(w)}R_w(s)$, see the proof of \cite[Prop.~12.4.7]{digne-michel:2020:book}. As $R_w(s)$ takes the value $1$ on regular unipotent elements, by \cite[Lem.~12.4.8]{digne-michel:2020:book}, so does $D_{\wt{\bG}}(\tilde\chi_{[s]})$. The last statement follows because the value of a character at a $p$-element is congruent to its degree modulo any maximal ideal of the ring of algebraic integers containing $p$, see \cite[Thm.~8.20]{Isaacs}.
\end{proof}

\begin{pa}\label{pa:B-param}
By \cref{prop:lin-chars-geo-lift} and the Lang--Steinberg theorem every linear character of $U$ trivial on $\Der(\bU)^F$ is $\xi^{\vee}$ for a unique $\xi \in \cA(\bU,2)^F$, whose support is stable under the permutation $\rho = \tau_F$ of $\Delta$ from \cref{pa:F-action}. If $\xi$ has support $I$ then $\xi$ is $\wt{\bT}$-conjugate to $\eta_I$ by \cref{pa:B-orbits}, and as the stabiliser $\wt{\bZ}_I$ of $\eta_I$ in $\wt{\bT}$ is connected, $\xi$ is $\wt{T}$-conjugate to $\eta_I$ by the Lang--Steinberg theorem.

As $\wt{B}/U \cong \wt{T}$ is abelian, Clifford's theorem shows that we have a bijection $(\wt{\bX}^{\star})^{F^{\star}} \to \Irr{\wt{B}/{\Der(\bU)^F}}$ given by
\begin{equation*}
    (I,z) \mapsto \Ind_{U\wt{Z}_I}^{\wt{B}}(\eta_I^{\vee}\cdot\hat{z}),
\end{equation*}
where $\hat{z} \in \Irr{\wt{Z}_I}$ is given by \cref{lem:char-tori-param} and $\eta_I^{\vee}\cdot\hat{z}$ is as in \cref{pa:gelfand-graev}. Note that $\wt{B}_{\eta_I^{\vee}} = U\wt{Z}_I$ and similarly $B_{\eta_I^{\vee}} = UZ_I$.

This bijection does not depend on $\eta$, because any other regular element of $\cA(\bU,2)^F$ is ${}^x\eta$ for some $x \in \wt{T}$, and $({}^x\eta)_I = {}^x\eta_I$. We denote by 
\begin{equation*}
\wt\Omega : \Irr[\reg]{\wt{G}} \to \Irr{\wt{B}/{\Der(\bU)^F}}
\end{equation*}
the bijection satisfying $\wt\Omega(\tilde\chi_{[s]}) = \Ind_{U\wt{Z}_I}^{\wt{B}}(\eta_I^{\vee}\cdot\hat{z})$ when $\wt\Theta([s]) = (I,z)$, see \cref{cor:Theta-fixed}.
\end{pa}

\begin{rem}
For the groups considered in \cite{Maslowski} such a parameterisation of the characters of $\wt{B}$ is given in \cite[Thm.~8.6, Thm.~10.8]{Maslowski}, and the analogues of (i)--(iii) of \cref{prop:Omega-tilde} below are \cite[Thm.~15.3, Thm.~15.1, Prop.~15.2]{Maslowski}. However, his bijection differs from ours in general. Where we use the $W$-orbit sums of the fundamental dominant coweights, Maslowski uses the characters of the simple modules of the dual group with these highest weights, see \cite[\S14]{Maslowski}. The two coincide when every fundamental dominant coweight is minuscule, as in type $\mathsf{A}$, but not in general. With some minor modifications, the same arguments could be used if the orbit sums are replaced by the characters of the simple modules.
\end{rem}

\begin{pa}\label{pa:xi-phi}
Let $\phi \in \wt{A}$ commute with $F$. If $\xi \in \cA(\bU,2)^F$ then $\xi^{\vee}\circ\phi$ is trivial on $\Der(\bU)^F$, so there is a unique $\xi^{\phi} \in \cA(\bU,2)^F$ with $(\xi^{\phi})^{\vee} = \xi^{\vee}\circ\phi$. For $v \in \Ab(\bU)$ and $I \subseteq \Delta$ we set $v_I = \sum_{\alpha \in I} v_{\alpha}$. If $I \subseteq \Delta/\rho$ and $\xi$ is regular then $\xi_I^{\vee}(v) = \xi^{\vee}(v_I)$ for all $v \in \Ab(\bU)^F$, by \cref{prop:lin-chars-geo-lift}. As $\phi(V_{\alpha}) = V_{\tau_{\phi}(\alpha)}$ we have $\phi(v)_I = \phi(v_J)$ with $J = \tau_{\phi}^{-1}(I)$. Hence $\xi^{\phi}$ is regular and
\begin{equation*}
\xi_I^{\vee}\circ\phi = (\xi^{\phi})_J^{\vee}.
\end{equation*}
\end{pa}

\begin{prop}\label{prop:Omega-tilde}
Let $\tilde\chi \in \Irr[\reg]{\wt{G}}$ and $\wt\Omega(\tilde\chi) = \Ind_{U\wt{Z}_I}^{\wt{B}}(\eta_I^{\vee}\cdot\tilde\theta)$, with $\tilde\theta \in \Irr{\wt{Z}_I}$.
\begin{enumerate}
    \item If $\mu \in \Irr{\wt{G}/\rO^{p'}(\wt{G})}$ then $\wt\Omega(\mu\tilde\chi) = \mu\wt\Omega(\tilde\chi)$.
    \item If $\phi \in \wt{A}$ commutes with $F$ then $\wt\Omega(\tilde\chi \phi) = \wt\Omega(\tilde\chi)\phi$.
    \item We have $\omega_{\tilde\chi} = \Res_{\rZ(\wt{G})}^{\wt{Z}_I}(\tilde\theta)$.
    \item If $\tau \in \cG$ then $\wt\Omega(\tau\tilde\chi) = \tau\wt\Omega(\tilde\chi)$. If $\tau$ fixes all roots of unity of order prime to $p$ then $\tau\tilde\chi = \tilde\chi$.
\end{enumerate}
\end{prop}

\begin{proof}
Let $\tilde\chi = \tilde\chi_{[s]}$ and $\wt\Theta([s]) = (I,z)$, so $\tilde\theta = \hat{z}$. We use \cite[Prop.~10.1.2]{digne-michel:2020:book}, the character formula for $R_w(s)$, and \cref{lem:char-tori-param}(ii) throughout.

(i). By \cite[Prop.~11.4.12, Rem.~11.4.14]{digne-michel:2020:book} the character $\mu = \widehat{z_0}$ corresponds to an element $z_0 \in ((\wt{\bT}^{\star})^W)^{F^{\star}}$, and by \cite[Prop.~11.4.8(i)]{digne-michel:2020:book} its restriction to an $F$-stable maximal torus of type $w \in W$ is the character $(\widehat{z_0})_w$ of \cref{pa:tori-dual-bij}. By the character formula, $R_w(s)\mu = R_w(sz_0)$, and as $z_0$ is $W$-invariant and $F^{\star}$-fixed we get $\tilde\chi_{[s]}\mu = \tilde\chi_{[sz_0]}$. On the other hand, 
\begin{equation*}
\Ind_{U\wt{Z}_I}^{\wt{B}}(\eta_I^{\vee}\cdot\hat{z})\mu
=
\Ind_{U\wt{Z}_I}^{\wt{B}}(\eta_I^{\vee}\cdot \hat{z}\Res_{\wt{Z}_I}^{\wt{B}}(\mu))
=
\Ind_{U\wt{Z}_I}^{\wt{B}}(\eta_I^{\vee}\cdot \widehat{z\iota_I^{\star}(z_0)})
\end{equation*}
so the statement follows from \cref{lem:Theta-linear}.

(ii). By \cite[Prop.~11.3.10]{digne-michel:2020:book} we have $R_w(s)\circ\phi = R_{w'}(\phi^{\star}(s))$, where $\phi(w') = w$, because $\phi\circ w'F = wF\circ\phi$ on $\wt{\bT}$. As $\phi^{\star}\circ\phi(w') = w'\circ\phi^{\star}$ and $\ell(w') = \ell(w)$ this gives $\tilde\chi_{[s]}\circ\phi = \tilde\chi_{[\phi^{\star}(s)]}$. On the other hand, by \cref{pa:xi-phi} we have $\eta_I^{\vee}\circ\phi = (\eta^{\phi})_J^{\vee}$ with $J = \tau_{\phi}^{-1}(I)$, and $\eta^{\phi}$ is $\wt{T}$-conjugate to $\eta$. As $\phi(\wt{\bZ}_J) = \wt{\bZ}_I$ we get
\begin{equation*}
\Ind_{U\wt{Z}_I}^{\wt{B}}(\eta_I^{\vee}\cdot\hat{z})\circ\phi = \Ind_{U\wt{Z}_J}^{\wt{B}}(\eta_J^{\vee}\cdot\widehat{\phi^{\star}(z)}),
\end{equation*}
and $(J,\phi^{\star}(z)) = \phi^{\star}(I,z) = \wt\Theta(\phi^{\star}([s]))$ by \cref{prop:Theta-Aso}.

(iii). If $z_1 \in \rZ(\wt{G})$ then $R_w(s)(z_1g) = \hat{s}_w(z_1)R_w(s)(g)$ for all $g \in \wt{G}$, so $\omega_{\tilde\chi} = \Res_{\rZ(\wt{G})}^{\wt{\bT}^{wF}}(\hat{s}_w)$ is the character determined by $\iota_{\Delta}^{\star}(s) \in \wt{\bZ}_{\Delta}^{\star}$. Similarly, $\Res_{\rZ(\wt{G})}^{\wt{Z}_I}(\hat{z})$ is determined by $j^{\star}(z)$, where $j : \wt{\bZ}_{\Delta} \to \wt{\bZ}_I$ is the inclusion. As $\pi_{\Delta}(\alpha) = 0$ for $\alpha \in \Delta$ and $\sigma^{\chi^*} = e^{\chi^*}$ for $\chi \in \cB\setminus\Delta$, we have 
\begin{equation*}
\iota_{\Delta}^{\star}(s) = \sum_{\chi \in \cB\setminus\Delta}\pi_{\Delta}(\chi)\otimes\sigma^{\chi^*}(s) = j^{\star}(z).
\end{equation*}

(iv). Let $m = \abs{\wt{G}}_{p'}$. There exist $a \geqslant 0$ and $k \in \FF_p^{\times}$ such that $\tau(\zeta) = \zeta^{p^a}$ for all $\zeta \in \mu_m$ and $\nu(\tau) = k$. As Green functions are integer valued \cite[\S13.2]{digne-michel:2020:book} the character formula gives $\tau R_w(s) = R_w(s^{p^a})$, so $\tau\tilde\chi_{[s]} = \tilde\chi_{[s^{p^a}]}$. In particular, if $\tau$ fixes $\mu_m$ then $\tau\tilde\chi = \tilde\chi$. The set of all $t \in \wt{\bT}$ with $\alpha(t) = k$ for all $\alpha \in \Delta$ is a coset of $\rZ(\wt{\bG})$, which is $F$-stable by \cref{pa:F-action} because $k^p = k$. As $\rZ(\wt{\bG})$ is connected, the Lang--Steinberg theorem shows this coset contains an element $t \in \wt{T}$, so ${}^t\xi = k\xi$ for all $\xi \in \cA(\bU,2)^F$, see \cref{pa:gelfand-graev}. Hence
\begin{align*}
\tau\Ind_{U\wt{Z}_I}^{\wt{B}}(\eta_I^{\vee}\cdot\hat{z}) = \Ind_{U\wt{Z}_I}^{\wt{B}}((k\eta_I)^{\vee}\cdot\hat{z}^{p^a}) = {}^t\Ind_{U\wt{Z}_I}^{\wt{B}}(\eta_I^{\vee}\cdot\widehat{z^{p^a}}) = \Ind_{U\wt{Z}_I}^{\wt{B}}(\eta_I^{\vee}\cdot\widehat{z^{p^a}}).
\end{align*}
As $\FF$ has characteristic $p$ we have $\sigma^{\gamma}(s^p) = \sigma^{\gamma}(s)^p$ for all $\gamma \in Y$, so $\wt\Theta([s^{p^a}]) = (I,z^{p^a})$.
\end{proof}

\begin{pa}\label{pa:def-Omega}
Let $\tilde\chi \in \Irr[\reg]{\wt{G}}$ and let $\xi \in \cA(\bU,2)_{\reg}^F$. By \cref{thm:GG-con-centre,lem:unique-lie-under-over} there exists a unique $\tilde\chi_{\xi} \in \Irr[\reg]{G}$ satisfying
\begin{equation*}
(U,\xi^{\vee}) \leq (G,\tilde\chi_{\xi}) \unlhd (\wt{G},\tilde\chi).
\end{equation*}
Note that ${}^x\tilde\chi_{\xi} = \tilde\chi_{{}^x\xi}$ for all $x \in \wt{T}$. As $\Gamma^{\wt{G}}_{\xi} = \Ind_G^{\wt{G}}(\Gamma_{\xi}^G)$ we see that
\begin{equation*}
\Irr[\reg]{G} = \{\tilde\chi_{\xi} \mid \tilde\chi \in \Irr[\reg]{\wt{G}}\text{ and }\xi \in \cA(\bU,2)_{\reg}^F\}.
\end{equation*}

By \cref{pa:B-param} we have $\wt\Omega(\tilde\chi) = \Ind_{U\wt{Z}_I}^{\wt{B}}(\xi_I^{\vee}\cdot\tilde\theta)$ for a unique $I \subseteq \Delta/\rho$ and $\tilde\theta \in \Irr{\wt{Z}_I}$. We set
\begin{equation*}
\Omega_{\reg}(\tilde\chi_{\xi}) = \Ind_{UZ_I}^{B}(\xi_I^{\vee}\cdot\theta),
\end{equation*}
where $\theta = \Res_{Z_I}^{\wt{Z}_I}(\tilde\theta)$. If $\psi = \Omega_{\reg}(\tilde\chi_{\xi})$ then, as the double cosets $B\backslash\wt{B}/U\wt{Z}_I$ are represented by $\wt{T}/\wt{Z}_IT$ and $B \cap U\wt{Z}_I = UZ_I$, the Mackey formula gives
\begin{equation*}
\Res_B^{\wt{B}}(\wt\Omega(\tilde\chi)) = \sum_{x \in \wt{T}/\wt{Z}_IT}{}^x\psi,
\end{equation*}
where ${}^x\psi = \Ind_{UZ_I}^{B}(({}^x\xi_I)^{\vee}\cdot\theta)$.
\end{pa}

\begin{lem}\label{lem:res-stabilisers}
Let $\tilde\chi \in \Irr[\reg]{\wt{G}}$ with $\wt\Omega(\tilde\chi) = \Ind_{U\wt{Z}_I}^{\wt{B}}(\xi_I^{\vee}\cdot\tilde\theta)$ as in \cref{pa:def-Omega}. Then $\Res_G^{\wt{G}}(\tilde\chi)$ and $\Res_B^{\wt{B}}(\wt\Omega(\tilde\chi))$ are multiplicity free, and the stabilisers in $\wt{G}$ and $\wt{B}$ of their irreducible constituents are $G\wt{Z}_I$ and $B\wt{Z}_I$ respectively.
\end{lem}

\begin{proof}
By \cref{pa:B-param} the character ${}^x\psi$ determines the $T$-orbit of ${}^x\xi_I$, so as $\wt{T}_{\xi_I} = \wt{Z}_I$ the characters ${}^x\psi$ in \cref{pa:def-Omega}, with $x \in \wt{T}/\wt{Z}_IT$, are distinct. This gives the statement for $\wt{B} = B\wt{T}$, compare \cite[Prop.~11.2, Prop.~11.3, Prop.~11.6]{Maslowski}.

The restriction $\Res_G^{\wt{G}}(\tilde\chi)$ is multiplicity free by \cref{pa:def-Omega}. As $\wt{G}/G$ is abelian, Clifford theory shows, see \cite[Problem~6.2]{Isaacs}, that if $\chi$ is a constituent then $\wt{G}_{\chi}$ is the intersection of the kernels of those $\mu \in \Irr{\wt{G}/G}$ with $\mu\tilde\chi = \tilde\chi$. By \cref{prop:Omega-tilde}(i) and \cref{pa:B-param} these are exactly the $\mu$ trivial on $\wt{Z}_I$, so $\wt{G}_{\chi} = G\wt{Z}_I$.
\end{proof}

\begin{lem}\label{lem:Omega-reg}
The character $\Omega_{\reg}(\chi)$ does not depend on the choice of $\tilde\chi$ and $\xi$, and 
\begin{equation*}
\Omega_{\reg} : \Irr[\reg]{G} \to \Irr{B/{\Der(\bU)^F}}
\end{equation*}
is a bijection. Moreover, $\Omega_{\reg}({}^x\chi) = {}^x\Omega_{\reg}(\chi)$ for all $x \in \wt{T}$.
\end{lem}

\begin{proof}
Any other character of $\wt{G}$ lying over $\chi$ is $\mu\tilde\chi$ with $\mu \in \Irr{\wt{G}/G}$, and 
\begin{equation*}
\wt\Omega(\mu\tilde\chi) = \Ind_{U\wt{Z}_I}^{\wt{B}}(\xi_I^{\vee}\cdot\tilde\theta\mu)
\end{equation*}
by \cref{prop:Omega-tilde}(i). As $\mu$ is trivial on $Z_I$ this does not change $\Omega_{\reg}(\chi)$. If $\chi = \tilde\chi_{{}^x\xi}$ with $x \in \wt{T}$ then ${}^x\chi = \chi$, so $x \in G\wt{Z}_I\cap\wt{T} = T\wt{Z}_I$ by \cref{lem:res-stabilisers}. Writing $x = ys$ with $y \in T$ and $s \in \wt{Z}_I$ we have $({}^x\xi)_I = {}^y\xi_I$, so
\begin{equation*}
\Ind_{UZ_I}^{B}(({}^x\xi)_I^{\vee}\cdot\theta) = {}^y\Ind_{UZ_I}^{B}(\xi_I^{\vee}\cdot\theta) = \Ind_{UZ_I}^{B}(\xi_I^{\vee}\cdot\theta).
\end{equation*}
The same calculation shows $\Omega_{\reg}({}^x\chi) = {}^x\Omega_{\reg}(\chi)$.

By \cref{pa:def-Omega,lem:res-stabilisers}, $\Omega_{\reg}$ maps the irreducible constituents of $\Res_G^{\wt{G}}(\tilde\chi)$ bijectively onto those of $\Res_B^{\wt{B}}(\wt\Omega(\tilde\chi))$. Two irreducible characters of $\wt{G}$ have a common constituent on restriction to $G$ if and only if they differ by some $\mu \in \Irr{\wt{G}/G}$, and similarly for $\wt{B}$. As $\wt\Omega$ is a bijection commuting with $\Irr{\wt{G}/G}$, by \cref{prop:Omega-tilde}(i), $\Omega_{\reg}$ is a bijection.
\end{proof}

\begin{rem}
For the groups considered in \cite{Maslowski} a bijection compatible with diagonal automorphisms and central characters is given in \cite[Thm.~15.4]{Maslowski}. There the bijection on each orbit of diagonal automorphisms is chosen by hand, which Maslowski describes as ``somewhat arbitrary''. \Cref{lem:Omega-reg} shows that no such choice is needed.
\end{rem}

Before giving the proof of \cref{thm:A} we recall the following elementary number theoretic fact. In the following $\mu_{p'}$ is the group of all roots of unity of order prime to $p$ as in \cref{pa:kappa}.

\begin{lem}\label{lem:inertia-cyclotomic}
For any $\tau \in \cG$ there exists $\sigma \in \cG$ that fixes every element of $\mu_{p'}$ and agrees with $\tau$ on the group $\mu_{p^{\infty}} \leqslant (\QQ_p^{\ab})^{\times}$ of roots of unity of $p$-power order. In particular, $\nu(\sigma) = \nu(\tau)$.
\end{lem}

\begin{proof}
This follows from the fact that $\QQ_p^{\ab} = \QQ_p^{\ur}\QQ_p(\mu_{p^{\infty}})$ is the compositum of the maximal unramified extension $\QQ_p^{\ur}/\QQ_p$, obtained by adjoining all $p'$-roots of unity, and the totally ramified extension $\QQ_p(\mu_{p^{\infty}})/\QQ_p$ obtained by adjoining all roots of unity of $p$-power order, see \cite[Ch.~IV, \S4, Rem.~2]{serre:1979:local-fields}.
\end{proof}

We now show that the bijection $\Omega_{\reg} : \Irr[\reg]{G} \to \Irr{B/\Der(\bU)^F}$ defined above satisfies some of the properties in \cref{thm:A}.

\begin{prop}\label{prop:Omega-reg-i-iv}
The bijection $\Omega_{\reg}$ satisfies (i)--(iv) of \cref{thm:A}.
\end{prop}

\begin{proof}
Let $\chi = \tilde\chi_{\xi} \in \Irr[\reg]{G}$ and let $\psi := \Omega_{\reg}(\chi) = \Ind_{UZ_I}^{B}(\xi_I^{\vee}\cdot\theta)$.

(i). As $\rO^{p'}(\wt{G}) = \rO^{p'}(G)$ we may consider $G/\rO^{p'}(G)$ as a subgroup of the abelian group $\wt{G}/\rO^{p'}(\wt{G})$, so $\mu$ extends to some $\tilde\mu \in \Irr{\wt{G}/\rO^{p'}(\wt{G})}$. Now $\mu\chi$ lies under $\tilde\mu\tilde\chi$ and over $\xi^{\vee}$, because $\mu$ is trivial on $U$. As $\wt\Omega(\tilde\mu\tilde\chi) = \Ind_{U\wt{Z}_I}^{\wt{B}}(\xi_I^{\vee}\cdot\tilde\theta\tilde\mu)$ by \cref{prop:Omega-tilde}(i), we get
\begin{equation*}
\Omega_{\reg}(\mu\chi) = \Ind_{UZ_I}^{B}(\xi_I^{\vee}\cdot\theta\mu) = \mu\psi.
\end{equation*}

(ii). By \cref{pa:Aso-F} we have $\phi = c_g\gamma$ with $\gamma \in \rC_{\Pin_{\eta}}(F)$ and $g^{-1}F(g) \in \rZ(\bG)$. As $\phi$ and $\gamma$ stabilise $\bB$ we have $g \in \bB$. As $\rZ(\wt{\bG})$ is connected there exists $z \in \rZ(\wt{\bG})$ with $gz \in \wt{B}$, and $c_g = c_{gz}$ on $\bG$. As $\wt{B} = U\wt{T}$, \cref{lem:Omega-reg} shows that we may assume $\phi = \gamma$. Then $\chi\circ\phi$ lies under $\tilde\chi\circ\tilde\phi$ and over $\xi^{\vee}\circ\tilde\phi = (\xi^{\tilde\phi})^{\vee}$, see \cref{pa:xi-phi}. As $\tilde\phi(\wt{\bZ}_J) = \wt{\bZ}_I$, where $J = \tau_{\phi}^{-1}(I)$, \cref{prop:Omega-tilde}(ii) and \cref{pa:xi-phi} give
\begin{equation*}
\wt\Omega(\tilde\chi\circ\tilde\phi) = \Ind_{U\wt{Z}_J}^{\wt{B}}((\xi^{\tilde\phi})_J^{\vee}\cdot\tilde\theta\circ\tilde\phi).
\end{equation*}
Hence
\begin{equation*}
\Omega_{\reg}(\chi\circ\phi) = \Ind_{UZ_J}^{B}((\xi^{\tilde\phi})_J^{\vee}\cdot\theta\circ\phi) = \psi\circ\phi.
\end{equation*}

(iii). As $\rZ(G) \leqslant \rZ(\wt{G}) \cap Z_I$, \cref{prop:Omega-tilde}(iii) gives 
\begin{equation*}
\omega_{\chi} = \Res_{\rZ(G)}^{\wt{Z}_I}(\tilde\theta) = \Res_{\rZ(G)}^{Z_I}(\theta) = \Res_{\rZ(G)}^{\rZ(B)}(\omega_{\psi}).
\end{equation*}

(iv). Let $\sigma \in \cG$ and $k = \nu(\sigma)$. Then $\sigma\chi$ lies under $\sigma\tilde\chi$ and over $\sigma(\xi^{\vee}) = (k\xi)^{\vee}$. By \cref{prop:Omega-tilde}(iv),
\begin{equation*}
\wt\Omega(\sigma\tilde\chi) = \sigma\wt\Omega(\tilde\chi) = \Ind_{U\wt{Z}_I}^{\wt{B}}((k\xi)_I^{\vee}\cdot\sigma\tilde\theta),
\end{equation*}
so
\begin{equation*}
\Omega_{\reg}(\sigma\chi) = \Ind_{UZ_I}^{B}((k\xi_I)^{\vee}\cdot\sigma\theta) = \sigma\psi.
\end{equation*}
In particular, $\QQ_p(\chi) = \QQ_p(\psi)$.
\end{proof}

We now move on to showing that $\Omega_{\reg}$ satisfies (v) of \cref{thm:A}. The argument follows that of Turull \cite[Thm.~4.11]{turull:2008:strengthening}, where the case $\SL_n(q) \leqslant \GL_n(q)$ is considered.

\begin{thm}\label{thm:Omega-reg-v}
The bijection $\Omega_{\reg}$ satisfies (v) of \cref{thm:A}.
\end{thm}

\begin{proof}
If $\Delta = \emptyset$ then $G = B$ is abelian and there is nothing to show, so assume $\Delta \neq \emptyset$. Let $\chi = \tilde\chi_{\xi}$ and $\psi := \Omega_{\reg}(\chi) = \Ind_{UZ_I}^{B}(\xi_I^{\vee}\cdot\theta)$ be as in the proof of \cref{prop:Omega-reg-i-iv}. Let $\EE = \QQ_p(\chi) = \QQ_p(\psi)$ and $\LL = \EE(\zeta_p)$, where $\zeta_p$ is a primitive $p$th root of unity, and let $n = [\LL:\EE]$. Choose $\sigma \in \cG_{\psi}$ whose restriction generates $\cG_{\psi}/\cG_{\LL} \cong \Gal(\LL/\EE)$ and let $k = \nu(\sigma)$, which has order $n$.

By \cref{lem:inertia-cyclotomic} there exists a $\sigma' \in \cG$, fixing all $p'$-roots of unity, such that $\nu(\sigma') = k$. As $\sigma\psi = \psi$ the restriction $\Res_U^B(\psi)$ contains $\sigma(\xi_I^{\vee}) = (k\xi_I)^{\vee}$ so $k\xi_I$ is $T$-conjugate to $\xi_I$. Therefore,
\begin{equation*}
\sigma'\psi = \Ind_{UZ_I}^{B}((k\xi_I)^{\vee}\cdot\theta) = \psi.
\end{equation*}
Hence, $\sigma'$ fixes $\EE$, and as $\nu(\sigma') = \nu(\sigma)$ it has the same restriction to $\LL$ as $\sigma$. Replacing $\sigma$ by $\sigma'$ we may therefore assume that $\sigma$ fixes all $p'$-roots of unity. In particular, $\sigma\tilde\chi = \tilde\chi$ by \cref{prop:Omega-tilde}(iv) and $\sigma\tilde\theta = \tilde\theta$. Let $t \in \wt{T}$ be such that ${}^t(k\xi) = \xi$. Then $\chi = \sigma\chi$ lies under $\tilde\chi$ and over $(k\xi)^{\vee}$, so $\chi = \tilde\chi_{k\xi} = {}^{t^{-1}}\chi$ and $t \in T\wt{Z}_I$ by \cref{lem:res-stabilisers}. As $k^n = 1$, $t^n$ fixes $\xi$, so $t^n \in \wt{T}_{\xi} = \rZ(\wt{G})$.

By \cref{lem:unique-lie-under-over} there exist unique extensions $\hat{\chi} \in \Irr{\wt{G}_{\chi}}$ and $\hat{\psi} \in \Irr{\wt{B}_{\psi}}$ satisfying
\begin{equation*}
(G,\chi) \leqslant (\wt{G}_{\chi},\hat{\chi}) \leqslant (\wt{G},\tilde\chi)
\qquad\text{and}\qquad
(B,\psi) \leqslant (\wt{B}_{\psi},\hat{\psi}) \leqslant (\wt{B},\tilde\psi),
\end{equation*}
where $\tilde\psi = \widetilde{\Omega}(\tilde\chi)$. By \cref{lem:res-stabilisers} we have $\wt{G}_{\chi} = G\wt{Z}_I$ and $\wt{B}_{\psi} = B\wt{Z}_I$, so $t \in \wt{G}_{\chi} \cap \wt{B}_{\psi}$. As $\sigma$ fixes $\tilde\chi$ and $\chi$, the uniqueness of $\hat\chi$ gives $\sigma\hat\chi = \hat\chi$. Similarly, $\sigma\tilde\psi = \wt\Omega(\sigma\tilde\chi) = \tilde\psi$ by \cref{prop:Omega-tilde}(iv) and $\sigma\psi = \psi$, so $\sigma\hat\psi = \hat\psi$. Moreover, as $\rZ(\wt{G}) \leqslant \wt{Z}_I$ is central in $\wt{B}$ and $\tilde\psi = \Ind_{U\wt{Z}_I}^{\wt{B}}(\xi_I^{\vee}\cdot\tilde\theta)$, both $\tilde\psi$ and $\hat\psi$ lie over $\Res_{\rZ(\wt{G})}^{\wt{Z}_I}(\tilde\theta)$. If $I = \emptyset$ then $\psi$ is linear, hence so is $\hat\psi$.

We claim that
\begin{equation*}
[\chi]_{\QQ_p} = [(\LL/\EE,\sigma,\tilde\theta(t^n)\hat\chi(h)^{-n})]
\qquad\text{and}\qquad
[\psi]_{\QQ_p} = [(\LL/\EE,\sigma,\tilde\theta(t^n)\hat\psi(h')^{-n})]
\end{equation*}
as elements of $\Br{\EE}$, for some $h \in tG$ and $h' \in tB$ with $\hat\chi(h) \neq 0 \neq \hat\psi(h')$. As $t^n \in \rZ(\wt{G})$, both $\hat\chi$ and $\hat\psi$ lie over $\Res_{\rZ(\wt{G})}^{\wt{Z}_I}(\tilde\theta)$, by \cref{prop:Omega-tilde}(iii) and the definition of $\hat\psi$. Assuming $I \neq \emptyset$ then both equalities follow by applying \cref{thm:Brauer-class-descent} to 
\begin{equation*}
(U,\xi^{\vee}) \leqslant (G,\chi) \leqslant (\wt{G}_{\chi},\hat\chi)
\qquad\text{and}\qquad
(U,\xi_I^{\vee}) \leqslant (B,\psi) \leqslant (\wt{B}_{\psi},\hat\psi).
\end{equation*}
If $I = \emptyset$ then $\hat\psi$ is linear and taking $h' = t$ both sides of the second equality are trivial.

It remains to show that $e := \hat\chi(h)/\hat\psi(h') \in \EE$, because then 
\begin{equation*}
\tilde\theta(t^n)\hat\chi(h)^{-n} = \rN_{\LL/\EE}(e)^{-1}\tilde\theta(t^n)\hat\psi(h')^{-n}
\end{equation*}
and the class of $(\LL/\EE,\sigma,b)$ only depends on $b$ modulo $\rN_{\LL/\EE}(\LL^{\times})$, see \cref{pa:cyclic-field-ext}. If $\tau \in \cG_{\chi}$ then $\tau\tilde\chi = \mu\tilde\chi$ for some $\mu \in \Irr{\wt{G}/G}$, because $\tau\tilde\chi$ lies over $\tau\chi = \chi$ and $\wt{G}/G$ is abelian, so $\tau\hat\chi = \mu\hat\chi$ and $\tau(\hat\chi(h)) = \mu(t)\hat\chi(h)$. By \cref{prop:Omega-tilde}(i) and (iv), $\tau\wt\Omega(\tilde\chi) = \mu\wt\Omega(\tilde\chi)$, and as $\tau$ fixes $\psi$, the uniqueness of $\hat\psi$ gives $\tau\hat\psi = \mu\hat\psi$, so $\tau(\hat\psi(h')) = \mu(t)\hat\psi(h')$. Hence, $\tau(e) = e$.
\end{proof}

\begin{proof}[of \cref{thm:A}]
By \cref{prop:Omega-reg-i-iv,thm:Omega-reg-v} the bijection $\Omega_{\reg}$ satisfies (i)--(v) of \cref{thm:A}, so by \cref{prop:reduction-to-regular} the map $\Omega(\chi) := \Omega_{\reg}(\chi^*)$ is a bijection $\Irr[\ss]{G} \to \Irr{B/{\Der(\bU)^F}}$ satisfying (i)--(v). It remains to prove (vi) and (vii), and we start with (vii) as we use this statement in the proof of (vi).

(vii). Let $\chi \in \Irr[\ss]{G}$, so $\Omega(\chi) = \Omega_{\reg}(\chi^*)$, and let $\tilde\chi \in \Irr[\reg]{\wt{G}}$ lie over $\chi^*$. By \cite[Prop.~11.3.10]{digne-michel:2020:book} we have $D_{\bG}\circ\Res_G^{\wt{G}} = \Res_G^{\wt{G}}\circ D_{\wt{\bG}}$. As $D_{\bG}$ commutes with the action of $\wt{G}$, \cref{lem:res-stabilisers} gives, with $I$ as in \cref{pa:def-Omega},
\begin{equation*}
\tilde\chi^*(1) = \abs{\wt{T}/T\wt{Z}_I}\chi(1) \qquad\text{and}\qquad \wt\Omega(\tilde\chi)(1) = \abs{\wt{T}/T\wt{Z}_I}\Omega(\chi)(1).
\end{equation*}
By \cref{lem:dual-reg-degree} we have $\tilde\chi^*(1) \equiv \pm1 \pmod{p}$. If $\bS$ is a torus with Frobenius root $F$ then 
\begin{equation*}
\abs{\bS^F} = \abs{\det(F^*-1 \mid X(\bS))} \equiv \pm1 \pmod{p},
\end{equation*}
because some power of $F^*$ is divisible by $p$ \cite[Prop.~4.4.9, Lem.~4.2.5]{digne-michel:2020:book}. As $\wt{\bZ}_I$ is connected, $\wt{T}/\wt{Z}_I = (\wt{\bT}/\wt{\bZ}_I)^F$, and (vii) follows.

(vi). The block $\mathfrak{b}$ of $\chi$ has defect group $U$. If $x \in \rC_B(U)$ is a $p'$-element then $x$ is $U$-conjugate to some $t \in T$ acting trivially on $\Ab(\bU)^F$, hence on $\Ab(\bU)$, so $x = t \in \rZ(G)$. As $\rC_G(U) \leqslant \rN_G(U) = B$ this shows that $U\rC_G(U) = U\times\rZ(G)$, whose blocks are the sets $\mathfrak{b}_{\theta} = \{\xi\times\theta \mid \xi \in \Irr{U}\}$ with $\theta \in \Irr{\rZ(G)}$.

By \cite[Cor.~9.21]{navarro:1998:characters-and-blocks} the induced block $\mathfrak{b}_{\theta}^B$ is the unique block of $B$ covering $\mathfrak{b}_{\theta}$, so it contains $\psi \in \Irr{B}$ if and only if $\Res_{\rZ(G)}^{\rZ(B)}(\omega_{\psi}) = \theta$. Moreover, we have $\mathfrak{b} = \mathfrak{b}_{\theta}^G$ for some $\theta \in \Irr{\rZ(G)}$ and the Brauer correspondent of $\mathfrak{b}$ is $\mathfrak{b}_{\theta}^B$ by \cite[Thm.~9.7]{navarro:1998:characters-and-blocks}. The definition of induced blocks implies that $\omega_{\chi}$ and $\theta$ agree modulo $p$ on $\rZ(G)$, so they agree because $\rZ(G)$ is a $p'$-group. Hence, (vi) follows from (iii).
\end{proof}

\section{Turull's Conjecture}\label{sec:turull}
\begin{pa}
In this section we deduce \cref{thm:turull} from \cref{thm:A}. For a finite group $X$ we denote by $\Irr[p']{X} \subseteq \Irr{X}$ the characters of $p'$-degree. If $\rO^{p'}(G) \leqslant H \leqslant G$ then $U$ is a Sylow $p$-subgroup of $H$ and $\rN_H(U) = B \cap H$. We first reduce to the case $H = G$ by realising $H$ as a central quotient of another finite reductive group.
\end{pa}

\begin{lem}\label{lem:isogeny-image}
If $\rO^{p'}(G) \leqslant H \leqslant G$ then there exists a connected reductive group $\bG'$ with a Frobenius root $F'$, and an isogeny $\pi : \bG' \to \bG$ satisfying $\pi F' = F\pi$, such that $\Ker(\pi) \leqslant \rZ(\bG')$ has order prime to $p$ and $\pi(\bG'^{F'}) = H$.
\end{lem}

\begin{proof}
By the Frattini argument $G = \rO^{p'}(G)\rN_G(U) = \rO^{p'}(G)T$, so $H = \rO^{p'}(G)(H\cap T)$ and $T/(H\cap T) \cong G/H$ is a $p'$-group. Let $X = X(\bT)$. In the notation of \cref{lem:char-tori-param} let $C \leqslant (\bT^{\star})^{F^{\star}}$ be the subgroup of those $s$ with $H \cap T \leqslant \Ker(\hat{s})$, and let $X' \subseteq X_{(p)}$ be the preimage of $C \leqslant \bT^{\star} = X_{(p)}/X$. Then $X'$ is a lattice containing $X$, and $X'/X = C \cong \Irr{T/(H\cap T)}$ has order prime to $p$.

We claim that $\iprod{x}{\wc\alpha} \in \ZZ$ for all $x \in X'$ and $\alpha \in \Phi$. Let $\pi_{\mathrm{sc}} : \bG_{\mathrm{sc}} \to \bG$ be the simply connected cover of $\Der(\bG)$, to which $F$ lifts, and let $\bT_{\mathrm{sc}} = \pi_{\mathrm{sc}}^{-1}(\bT)$. As $\bG_{\mathrm{sc}}^F$ is generated by its $p$-elements \cite[Rem.~11.4.14]{digne-michel:2020:book}, we have $\pi_{\mathrm{sc}}(\bT_{\mathrm{sc}}^F) \leqslant H\cap T$. Hence if $s = \lambda+X \in C$ then $\hat{s}\circ\pi_{\mathrm{sc}}$ is trivial on $\bT_{\mathrm{sc}}^F$, so $\pi_{\mathrm{sc}}^{\star}(s) = 1$ by \cref{lem:char-tori-param}, i.e., $\lambda\circ\pi_{\mathrm{sc}} \in X(\bT_{\mathrm{sc}})$. The claim follows because $\wc\Phi \subseteq Y(\bT_{\mathrm{sc}})$.

Let $Y' = \{\gamma \in Y(\bT) \mid \iprod{x}{\gamma} \in \ZZ$ for all $x \in X'\}$. By the claim $(X',\Phi,Y',\wc\Phi)$ is a root datum, and we let $\bG'$ be a connected reductive group with maximal torus $\bT'$ realising it. As $F^{\star}$ fixes $C$ pointwise we have $(F^*-1)X' \subseteq X$, so $F^*$ stabilises $X'$. Fixing pinnings of $\bG$ and $\bG'$, with that of $\bG$ stabilised by $F$, see \cref{pa:A-action}, and arguing as in the proof of \cref{prop:lift-asogenies}, \cite[Prop.~3.13]{taylor:2019:the-structure-of-root-data} gives unique isotypies of pinned groups $\pi : \bG' \to \bG$ and $F' : \bG' \to \bG'$ inducing the inclusion $X \to X'$ and $F^*|_{X'}$ respectively, and $\pi F' = F\pi$. Some power of $F^*$ is multiplication by a power of $p$ on $X$, hence on $X'$, so $F'$ is a Frobenius root. Moreover, $\pi$ is an isogeny that is an isomorphism on each root subgroup, and $\Ker(\pi) \leqslant \bT'$ is central with character group $X'/X = C$.

It remains to show $\pi(G') = H$, where $G' = \bG'^{F'}$ and $T' = \bT'^{F'}$. By \cite[Prop.~11.1.7(i)]{digne-michel:2020:book} a character $\chi \in X$ is trivial on $\pi(T')$ if and only if $\chi \in (F^*-1)X' = \Lang^*(X')$. Hence the characters of $T$ trivial on $\pi(T')$ are the $\hat{s}$ with $s \in C$, which are those trivial on $H \cap T$, so $\pi(T') = H\cap T$. As $\pi$ restricts to an isomorphism between the unipotent radicals of the Borel subgroups determined by $-\Phi^+$, we have $\pi(\rO^{p'}(G')) = \rO^{p'}(G)$. Since $G' = \rO^{p'}(G')T'$ we get $\pi(G') = \rO^{p'}(G)(H\cap T) = H$.
\end{proof}

\begin{pa}\label{pa:reduction-H}
Let $\pi : \bG' \to \bG$ be as in \cref{lem:isogeny-image}, and let $G' = \bG'^{F'}$, $B' = \pi^{-1}(\bB)^{F'}$ and $N = \Ker(\pi) \cap G'$. Then $N \leqslant \rZ(G')$ and $\pi$ induces isomorphisms $G'/N \cong H$ and $B'/N \cong B\cap H$. We identify $\Irr[p']{H}$ with the set of $\chi \in \Irr[p']{G'}$ for which $\omega_{\chi}$ is trivial on $N$, and similarly for $B \cap H$ and $B'$. As $\QQ_pH$ is a direct factor of $\QQ_pG'$ this changes neither character fields nor Brauer classes, and it is compatible with the action of $\Gal(\QQ_p^{\ab}/\QQ_p)$.

Suppose $\Psi' : \Irr[p']{G'} \to \Irr[p']{B'}$ is a bijection satisfying (iii)--(v) and (vii) of \cref{thm:A} for $G'$. By (iii) the characters $\omega_{\Psi'(\chi)}$ and $\omega_{\chi}$ agree on $\rZ(G') \geqslant N$, so $\Psi'$ restricts to a bijection $\Psi : \Irr[p']{H} \to \Irr[p']{B\cap H}$ satisfying (iv), (v), and (vii). Now $\rZ(H) \leqslant \rC_G(U) \cap \rC_G(U^-) \leqslant B \cap B^- = T$, where $U^- \leqslant \rO^{p'}(G)$ is the opposite Sylow $p$-subgroup, and an element of $T$ centralising $U$ lies in the kernel of every root, so $\rZ(H) = \rZ(G) \cap H$. As $\pi^{-1}(\rZ(\bG)) = \rZ(\bG')$, both being the intersection of the kernels of the roots, every element of $\rZ(H)$ is the image of an element of $\rZ(G')$, so $\Psi$ also satisfies (iii).

Finally, $\Psi$ satisfies (vi). Indeed, $U\rC_G(U) = U \times \rZ(G)$ by the proof of \cref{thm:A}, so $U\rC_H(U) = U\times\rZ(H)$. As the characters in $\Irr[p']{H}$ have degree prime to $p$, the argument given there shows that (vi) follows from (iii). It therefore suffices to find a bijection satisfying (iii)--(v) and (vii) when $H = G$, which we assume from now on.
\end{pa}

\begin{pa}\label{pa:exceptional-components}
The group $\Der(\bG)$ is the product of its closed normal simple subgroups, which $F$ permutes. The product of the subgroups in an $F$-orbit is an \emph{$F$-quasisimple component} of $\bG$, see \cite[\S1.5.14]{geck-malle:2020:the-character-theory-of-finite-groups-of-lie-type}, where such groups are called $F$-simple. We say that an $F$-quasisimple component $\bH$ of $\bG$ is \emph{exceptional} if $\bH^F$ is isomorphic to one of
\begin{equation*}
\Sp_{2n}(2)\ (n \geqslant 2),\quad G_2(2),\quad F_4(2),\quad {}^2B_2(2),\quad {}^2F_4(2),\quad G_2(3),\quad {}^2G_2(3).
\end{equation*}
In each case $p \in \{2,3\}$ and $\rZ(\bH)$ is trivial.

If $\bG$ has no exceptional $F$-quasisimple component then $\Der(U) = \Der(\bU)^F$. Indeed, as $\bU$ is unchanged, up to a bijective isogeny commuting with $F$, when we replace $\bG$ by the simply connected cover of its derived subgroup, we may assume that $\bG$ is simple and simply connected. The statement is then a result of Howlett \cite[Lem.~7]{howlett:1974:on-the-degrees-of-steinberg-characters}, see the comments following \cite[Def.~12.3.1]{digne-michel:2020:book}.
\end{pa}

\begin{thm}\label{thm:no-exceptional}
The following are equivalent:
\begin{enumerate}
    \item $\Irr[\ss]{G} = \Irr[p']{G}$,
    \item $\Der(U) = \Der(\bU)^F$,
    \item $\Irr{B/{\Der(\bU)^F}} = \Irr[p']{B}$.
\end{enumerate}
\end{thm}

\begin{proof}
Let $\bG \leqslant \wt{\bG}$ be the regular embedding of \cref{pa:setup-proof}. Let $\chi \in \Irr{G}$ lie under $\tilde\chi \in \Irr{\wt{G}}$. As $\tilde\chi(1)/\chi(1)$ divides $\abs{\wt{G}/G}$, which is prime to $p$, we have $\chi \in \Irr[p']{G}$ if and only if $\tilde\chi \in \Irr[p']{\wt{G}}$. Moreover, as Alvis--Curtis duality commutes with restriction from $\wt{G}$ to $G$, it follows from \cref{pa:def-Omega} that $\chi \in \Irr[\ss]{G}$ if and only if $\tilde\chi \in \Irr[\ss]{\wt{G}}$. Hence, $\Irr[\ss]{G} = \Irr[p']{G}$ if and only if $\Irr[\ss]{\wt{G}} = \Irr[p']{\wt{G}}$.

Let $\Gamma = \Gamma_{\eta}^{\wt{G}}$ and let $U_{\reg} \subseteq U$ be the set of regular unipotent elements in $U$. By \cite[Cor.~12.3.12]{digne-michel:2020:book}, $D_{\wt{\bG}}(\Gamma)$ is constant on the regular unipotent elements of $\wt{G}$ and zero elsewhere. As in \cite[Cor.~10.8]{deligne-lusztig:1976:representations-of-reductive-groups}, it follows that for any $\tilde\chi \in \Irr{\wt{G}}$ we have
\begin{equation}\label{eq:average-regular}
\frac{1}{\abs{U_{\reg}}}\sum_{u \in U_{\reg}}\tilde\chi(u) = [\tilde\chi,D_{\wt{\bG}}(\Gamma)] = \pm[\tilde\chi^*,\Gamma] =
\begin{cases}
\pm1 &\text{if }\tilde\chi \in \Irr[\ss]{\wt{G}},\\
0 &\text{otherwise}.
\end{cases}
\end{equation}
The set $U_{\reg}$ is a union of $\prod_{\cO \in \Delta/\rho}(q_{\cO}-1)$ cosets of $\Der(\bU)^F$, and the number of these cosets is coprime to $p$.

(ii) $\Leftrightarrow$ (iii). By Clifford's theorem
\begin{equation*}
\Irr[p']{B} = \Irr{B/{\Der(U)}} \supseteq \Irr{B/{\Der(\bU)^F}}.
\end{equation*}
Equality holds if and only if $\Der(U) = \Der(\bU)^F$.

(ii) $\Rightarrow$ (i). Assume $\Der(U) = \Der(\bU)^F$ and let $\tilde\chi \in \Irr{\wt{G}}$. If $u \in U_{\reg}$ then
\begin{equation}\label{eq:average-over-coset}
\frac{1}{\abs{\Der(U)}}\sum_{v \in u\Der(U)} \tilde\chi(v) = \sum_{\lambda \in \Irr{U/{\Der(U)}}} [\Res_U^{\wt{G}}(\tilde\chi),\lambda]\lambda(u),
\end{equation}
by \cite[Lem.~8.14(b)]{Isaacs} applied to $\Der(U) \lhd U$ and the trivial character of $U$. The right-hand side of \cref{eq:average-over-coset} is congruent to $\tilde\chi(1)$ modulo any maximal ideal of the ring of algebraic integers containing $p$, because $\lambda(u)$ is congruent to $1$ and the non-linear irreducible characters of $U$ have degree divisible by $p$. Hence, the left hand side of \cref{eq:average-regular} is congruent to $\tilde\chi(1)$ modulo $p$, so $\Irr[\ss]{\wt{G}} = \Irr[p']{\wt{G}}$.

(i) $\Rightarrow$ (ii). We prove the contrapositive. Assume $\Der(U) \neq \Der(\bU)^F$ and let $\lambda \in \Irr{U}$ be a linear character that is non-trivial on $\Der(\bU)^F$. As $D_{\wt{\bG}}(\Gamma)$ is constant on $U_{\reg}$, say with value $c$, and zero on $U \setminus U_{\reg}$ we have
\begin{equation*}
[D_{\wt{\bG}}(\Gamma),\Ind_U^{\wt{G}}(\lambda)] 
=
[\Res_U^{\wt{G}}(D_{\wt{\bG}}(\Gamma)),\lambda] 
=
\frac{c}{\abs{U}}\sum_{u \in U_{\reg}} \lambda(u^{-1}) = 0,
\end{equation*}
because $U_{\reg}$ is a union of cosets of $\Der(\bU)^F$ and $\lambda$ sums to zero over each of these cosets.

Suppose for a contradiction that $\Irr[\ss]{\wt{G}} = \Irr[p']{\wt{G}}$. Decomposing $\Ind_U^{\wt{G}}(\lambda)$ into irreducible characters, and discarding those whose degree is divisible by $p$, we get
\begin{equation*}
\Ind_U^{\wt{G}}(\lambda)(1) = \sum_{\psi \in \Irr{\wt{G}}} \psi(1)[\psi,\Ind_U^{\wt{G}}(\lambda)] \equiv \sum_{\psi \in \Irr[\ss]{\wt{G}}} \psi(1)[\psi,\Ind_U^{\wt{G}}(\lambda)] \pmod{p}.
\end{equation*}
By \cref{thm:GG-con-centre} each $\psi \in \Irr[\ss]{\wt{G}}$ is of the form $\pm D_{\wt{\bG}}(\tilde\chi_{[s]})$ for a unique $[s] \in (\wt{\bT}^{\star}/W)^{F^{\star}}$. The sign cancels in $\psi(1)[\psi,\Ind_U^{\wt{G}}(\lambda)]$, and $D_{\wt{\bG}}(\tilde\chi_{[s]})(1) \equiv 1 \pmod{p}$ by \cref{lem:dual-reg-degree}. As $\Gamma = \sum_{[s]} \tilde\chi_{[s]}$ we therefore have
\begin{equation*}
|\wt{G}/U|
=
\Ind_U^{\wt{G}}(\lambda)(1)
\equiv
\sum_{[s]} [D_{\wt{\bG}}(\tilde\chi_{[s]}),\Ind_U^{\wt{G}}(\lambda)]
=
[D_{\wt{\bG}}(\Gamma),\Ind_U^{\wt{G}}(\lambda)]
=
0 \pmod{p},
\end{equation*}
which is a contradiction because $U$ is a Sylow $p$-subgroup of $\wt{G}$. Hence, $\Irr[\ss]{\wt{G}} \neq \Irr[p']{\wt{G}}$, so $\Irr[\ss]{G} \neq \Irr[p']{G}$.
\end{proof}

\begin{pa}
If $\bG$ has no exceptional $F$-quasisimple component then \cref{thm:turull} follows from \cref{thm:A}, by \cref{pa:exceptional-components} and \cref{thm:no-exceptional}. Now suppose $\bH$ is an exceptional component of $\bG$ and let $\bK$ be the product of $\rZ^{\circ}(\bG)$ with the remaining $F$-quasisimple components. As $\rZ(\bH)$ is trivial, multiplication $\bH\times\bK \to \bG$ is a bijective isogeny, giving isomorphisms $\bH^F \times \bK^F \cong G$ and $(\bB\cap\bH)^F \times (\bB\cap\bK)^F \cong B$. 

Conditions (iii)--(v) and (vii) of \cref{thm:A} are compatible with direct products. By induction on the number of exceptional components, it suffices to prove \cref{thm:turull} when $G$ is one of the groups in \cref{pa:exceptional-components}. Then $\rZ(G)$ is trivial, so (iii) holds, and (vii) holds because $p \in \{2,3\}$, so only (iv) and (v) need to be shown.
\end{pa}

\begin{pa}[Characteristic $2$]
Suppose $p = 2$ and let $\chi \in \Irr[2']{G} \cup \Irr[2']{B}$. As explained in \cref{sec:intro}, the Schur index $m_{\QQ_2}(\chi)$ is $1$, so $[\chi]_{\QQ_2} = 0$. It therefore suffices to have a $\Gal(\QQ_2^{\ab}/\QQ_2)$-equivariant bijection $\Irr[2']{G} \to \Irr[2']{B}$. Such a bijection exists for any finite group by the McKay--Navarro conjecture for the prime $2$, proved by Ruhstorfer--Schaeffer Fry \cite{ruhstorfer-schaeffer-fry:2025:mckay-navarro-prime-2}, as the group $\cH$ of Galois automorphisms considered there acts on characters in the same way as $\Gal(\QQ_2^{\ab}/\QQ_2)$. See also Johansson \cite[Thm.~1.1]{johansson:2022:inductive-mckay-navarro}, who verifies the inductive McKay--Navarro condition for the derived subgroup of $G$ when it is simple.
\end{pa}

\begin{pa}[The groups ${}^2G_2(3)$ and $G_2(3)$]
Suppose $p = 3$, so that $G$ is ${}^2G_2(3)$ or $G_2(3)$. Here $U/\Der(U)$ is elementary abelian, of order $3^2$ and $3^3$ respectively, and the subgroup $\Der(\bU)^F/{\Der(U)}$ has order $3$. Computing the character tables of $G$, $B$ and $U$, and the class fusions between them, in GAP \cite{GAP}, one checks that the $\QQ_3$-character fields of $\Irr[3']{G}$ and $\Irr[3']{B}$ agree as multisets.

Moreover, one checks that for each $\chi \in \Irr[3']{G} \cup \Irr[3']{B}$ there is a linear character $\lambda \in \Irr{U}$, with $\lambda^3 = \triv_U$, that occurs with multiplicity $1$ in the restriction of $\chi$ to $U$ and satisfies one of the following:
\begin{enumerate}
    \item $\QQ(\lambda) \subseteq \QQ(\chi)$,
    \item $\lambda \neq \triv_U$ and $\lambda$ is $B$-conjugate to $\lambda^{-1}$.
\end{enumerate}
The code used for these checks, together with its output, is available at \cite{farmar-taylor:2026:gap-code}.

We claim that $[\chi]_{\QQ_3} = 0$. If (i) holds then $[\chi]_{\QQ_3} = [\lambda]_{\QQ_3(\chi)} = 0$ by \cref{lem:Schur-index-going-up}. If (ii) holds then, as $T \cong B/U$ is an elementary abelian $2$-group, there is an involution $t \in T$ such that ${}^t\lambda = \lambda^{-1}$. The character $\mu = \Ind_U^{U\langle t\rangle}(\lambda)$ is inflated from the irreducible character of degree $2$ of $U\langle t\rangle/\Ker(\lambda) \cong \mathfrak{S}_3$, which is afforded by a representation over $\QQ$. By Frobenius reciprocity $\mu$ occurs with multiplicity $1$ in the restriction of $\chi$ to $U\langle t\rangle$, so $[\chi]_{\QQ_3} = [\mu]_{\QQ_3(\chi)} = 0$ by \cref{lem:Schur-index-going-up}. Hence, any $\Gal(\QQ_3^{\ab}/\QQ_3)$-equivariant bijection $\Irr[3']{G} \to \Irr[3']{B}$ satisfies (iv) and (v) of \cref{thm:A}. Such a bijection exists because $\Gal(\QQ_3^{\ab}/\QQ_3)$ is abelian, so the characters in an orbit have the same character field, which determines the orbit up to isomorphism, and these fields agree as multisets.
\end{pa}

\section*{AI Statement}
During the preparation of this work the authors used Claude (Anthropic) to: revise and shorten the exposition, check the consistency of notation and cross-references, locate and verify bibliographic references, and draft parts of the text. A few statements were also improved by Claude. For instance, the argument in \cref{lem:Schur-index-going-up} showing that $[\chi]_{\LL} = [\eta]_{\LL}$ was provided by Claude; our original argument was more elementary but only showed that $m_{\LL}(\chi) = m_{\LL}(\eta)$. Moreover, \cref{sec:turull} was written by Claude, as was the GAP code used there, which the authors have checked. After using this tool, the authors thoroughly reviewed and edited the content as needed and take full responsibility for the content of the publication.

\printbibliography
\end{document}